\documentclass[11pt,a4paper]{article}
\usepackage[hmargin=26mm,vmargin=27mm]{geometry}
\usepackage{amsmath,amssymb,amsthm}
\usepackage{xcolor}
\definecolor{linkink}{HTML}{174972}
\usepackage[breaklinks=true,colorlinks=true,allcolors=linkink]{hyperref}
\hypersetup{pdftitle={Conditional Monte Carlo for the lower tail of real Wishart minima},
pdfauthor={Christian E. Häggblom},
pdfsubject={Conditional Monte Carlo, rare events and real Wishart matrices}}
\newcommand{\E}{\mathbb{E}}
\renewcommand{\P}{\mathbb{P}}
\newcommand{\R}{\mathbb{R}}
\DeclareMathOperator{\Var}{Var}
\DeclareMathOperator{\tr}{tr}
\DeclareMathOperator{\RV}{RV}
\newcommand{\norm}[1]{\left\lVert#1\right\rVert}
\newtheorem{theorem}{Theorem}[section]
\newtheorem{proposition}[theorem]{Proposition}
\newtheorem{lemma}[theorem]{Lemma}
\newtheorem{corollary}[theorem]{Corollary}
\theoremstyle{remark}
\newtheorem{remark}[theorem]{Remark}
\numberwithin{equation}{section}
\title{Conditional Monte Carlo for the lower tail\\of real Wishart minima}
\author{Christian E. Häggblom}

\date{12 December 2026}
\begin{document}
\maketitle
\begin{abstract}
We construct an unbiased Monte Carlo estimator for the lower tail of the
least singular value of a real matrix with independent centered Gaussian
columns of common positive definite covariance $MM^\top$. In the square
case, conditioning on a Gaussian radius replaces each matrix draw by one
Gaussian vector. Given the Frobenius norm of $M^{-1}$, each draw requires
one linear solve with $M$ and no spectral decomposition. We prove the sharp bound
$\pi/2-1$ on the relative variance of a single draw, uniformly in
dimension, covariance and threshold. Consequently, a sample size independent
of event rarity suffices for any fixed relative root mean square accuracy.
The same sample gives a simultaneous confidence band over all positive
thresholds. When the norm is unknown, we give a plug-in estimator and an
unbiased estimator with random cost.
For a fixed number of extra columns, a complementary Wishart draw yields
an unbiased estimator with relative moments of every fixed order bounded
uniformly in dimension, covariance and threshold.
\end{abstract}

\begingroup

\endgroup

\section{Introduction}
\label{sec:introduction}

Let $A$ be an $n\times n$ matrix with independent standard real Gaussian
entries and $M$ a deterministic invertible matrix. The columns of $MA$
have covariance $MM^\top$, and $s_{\min}(MA)^2$ is the smallest
eigenvalue of the Wishart matrix $MAA^\top M^\top$. How can we estimate
a very small lower-tail probability without computing the covariance
spectrum or waiting for a simulated matrix to fall in the tail?

Each draw uses a single Gaussian vector. Put $B=M^{-1}$ and
$Q=\|B\|_F^2$. For $\tau>0$, draw independent
$g_1,\ldots,g_N\sim N(0,I_n)$ and set
\begin{equation}\label{eq:factor-weight}
 Y_B(\tau,g)=1-\exp\{-\tau\|Bg\|_2-\tau^2Q/2\},\qquad
 \widehat p_N(\tau)=\frac1N\sum_{j=1}^N Y_B(\tau,g_j).
\end{equation}

\begin{theorem}[Square probability estimator]\label{thm:square}
For every $n,N\geq1$, invertible $M$ and $\tau>0$, set
$p=\P\{s_{\min}(MA)\leq\tau\}$. Then
\begin{equation}\label{eq:square-guarantee}
 \E\widehat p_N=p,\qquad
 \frac{\E(\widehat p_N-p)^2}{p^2}\leq\frac{\pi/2-1}{N}.
\end{equation}
For fixed $n$ and $N$ this bound is sharp over all $M$ and $\tau$.
\end{theorem}

Theorem~\ref{thm:representation} represents the minimum in distribution
using a Gaussian radius and an independent exponential variable.
Integrating out the exponential variable gives the conditional probability
in~\eqref{eq:factor-weight}. The mean radius determines the leading
term of the lower tail (Section~\ref{sec:ordering}), and its fluctuations
determine the worst relative variance (Section~\ref{sec:variance}).
Thus $N=\lceil(\pi/2-1)/\delta^2\rceil$ suffices for relative root mean
square error at most $\delta>0$.

\subsection{Properties of the square estimator}
\label{sec:intro-applications}

The opening question is particularly relevant when the spectrum is
unavailable, the factor changes between draws and the event is very rare.
To see how these features interact, distinguish the physical threshold
$\tau$ from the normalized threshold $\epsilon=\tau\sqrt Q$. Write
\[
 R=\frac{\|Bg\|_2}{\|B\|_F},\qquad
 Y_B(\tau,g)=1-e^{-\epsilon R-\epsilon^2/2}.
\]
A single radius supplies the weight at every threshold.
Let $C_B$ be the cost of applying $B$ and $S$ the cost of preparing
this operation and obtaining $Q$. Count arithmetic operations, elementary
functions and scalar random variates at unit cost. For $J$ prescribed
thresholds and relative root mean square error at most $\delta\in(0,1]$
at each, Theorem~\ref{thm:square} gives a work bound of
\[
 O\bigl(S+\delta^{-2}(C_B+n+J)\bigr).
\]
The $J$ sums require $O(n+J)$ storage beyond the matrix and its
workspace. Storing the $N$ radii instead permits later queries at
$O(N)$ work per threshold without further inverse actions.
Section~\ref{sec:simultaneous} gives simultaneous relative error bounds
for this use of the sample.

For an explicit dense $B$, both $C_B$ and the cost of summing its squared
entries are $O(n^2)$. Given dense $M$, factorization and $n$ coordinate
solves give $Q$ in $O(n^3)$ work, followed by one $O(n^2)$ solve per probe.
With inverse actions alone, summing $\|Be_i\|_2^2$ over a coordinate
basis costs $O(n(C_B+n))$. At a prescribed physical threshold,
Appendix~\ref{sec:actions} avoids this expense either by reusing the
probes to estimate $Q$ or by randomizing the work to retain unbiasedness.

If $M$ changes between draws, a spectral method may require a new
decomposition for each factor. Preparing an inverse action and obtaining
$Q$ can also incur repeated costs, but the probe law stays the same. For random $M$ independent of $A$ and $g$, averaging the conditional
mean over $M$ gives the unconditional probability. For independent
pairs $(M,g)$, the bound in~\eqref{eq:square-guarantee} still holds at
a common $\epsilon$ but can fail at a common $\tau$.
With row access to $B$, we can also sample $M$ and
$X=\sqrt Q\,s_{\min}(MA)$ conditional on $X\leq\epsilon$.
The expected number of proposals is at most $\sqrt{\pi/2}$
(Section~\ref{sec:conditional-sampling}).

As $\epsilon\downarrow0$, the weight divided by $\epsilon$ converges in
mean square to $R$. For fixed $M$, the mean and standard deviation
of $Y_B$ therefore both decrease linearly in $\epsilon$. In fact, the
relative variance is nonincreasing in the threshold, with supremum
$(\E R)^{-2}-1$. The same bound applies to positive integrals of the
weights over thresholds, including estimators of finite inverse moments
(Section~\ref{sec:integrated-tail}).

\subsection{Relation to other probability methods}
\label{sec:other}

Our square estimator and the event indicator in
Table~\ref{tab:probability-work} both use one application of $B$ per draw.
For an independent rate-one exponential $\xi$, the indicator
$I=\mathbf 1\{\xi\leq\epsilon R+\epsilon^2/2\}$ has mean $p$ by
Theorem~\ref{thm:representation}. Averaging $N$ independent indicators
gives relative mean square error $(1-p)/(Np)$. Averaging their
conditional means $Y_B(\tau,g)=\E[I\mid R]$ bounds that error by
$(\pi/2-1)/N$. Related gains arise in conditional Monte Carlo for
heavy-tailed sums~\cite{AsmussenKroese2006} and in importance
sampling~\cite{LEcuyerEtAl2010}.

\begin{table}[htbp]
\centering
\small
\caption{Sufficient work after setup for one threshold. The target
$0<\delta\leq1$ bounds the relative root mean square error for sampling
and the relative error for quadrature. Here $C=C_B+n$,
$P=(MM^\top)^{-1}$ and $k$ is the number of extra columns.}
\label{tab:probability-work}
\medskip
\setlength{\tabcolsep}{2pt}
\renewcommand{\arraystretch}{1.13}
\begin{tabular*}{\linewidth}{@{\extracolsep{\fill}}llll@{}}
\hline
Method & Required inputs & Work bound & Property \\
\hline
\multicolumn{4}{@{}l}{\textbf{Our square estimators}}\\
Main estimator \eqref{eq:factor-weight} & $g\mapsto Bg$, $Q$ & $O(C\delta^{-2})$ & Unbiased, band \eqref{eq:curve-band} \\
Plug-in (Prop.~\ref{prop:plugin}) & $g\mapsto Bg$ & $O(C\delta^{-2})$ & Downward bias \\
Randomized (Prop.~\ref{prop:randomized}) & $g\mapsto Bg$ & Expected $O(C\delta^{-2})$ & Unbiased \\
\noalign{\vskip 3pt}
\multicolumn{4}{@{}l}{\textbf{Comparison methods for square matrices}}\\
Event indicator $I$ & $g\mapsto Bg$, $Q$ & $O(C\delta^{-2}/p)$ & Unbiased \\
Midpoint quadrature & Spectrum of $B^\top B$ & $O(n\delta^{-4/3})$ & Deterministic \\
\noalign{\vskip 3pt}
\multicolumn{4}{@{}l}{\textbf{Our rectangular estimator}}\\
Wishart weight \eqref{eq:rect-all-weight} & Dense $P$ & $O_k(n^3\delta^{-2})$ & Unbiased, fixed $k$ \\
\hline
\end{tabular*}
\end{table}

\begin{samepage}
The choice of conditioning variable matters. Integrating out the radius
in Section~\ref{sec:conditioning} gives an unbiased scalar weight whose
relative variance grows as $1/p$ (Proposition~\ref{prop:conditioning}).
With the spectrum available, deterministic quadrature of the same
integral controls the relative error uniformly in the threshold
(Section~\ref{sec:positive-quadrature}). If $\E R$ is known, the approximation
$p\approx\epsilon\E R$ has relative error $O(\epsilon^2)$
as $\epsilon\downarrow0$, uniformly in dimension and covariance
(Corollary~\ref{cor:small-threshold}).
\par\end{samepage}

\begin{samepage}
If computing $Q$ is costly, both estimators in Appendix~\ref{sec:actions}
use only inverse actions at a prescribed physical threshold. The plug-in
estimator uses $N$ actions and has relative bias at most $2/N$ in magnitude.
The randomized estimator is unbiased and uses $5N$ actions on average
for $N$ replicates. The number of actions has infinite variance.
At a prescribed accuracy, the expected work also depends on the
number of replicates required by the variance bound in
Proposition~\ref{prop:randomized}.
\par\end{samepage}

For an $n\times(n+k)$ matrix, we propose a value of the normalized
minimum within the target interval and draw a Wishart matrix on the orthogonal complement of a
random direction. Factoring out $\epsilon^{k+1}$ and choosing the
proposal as in Corollary~\ref{cor:rect-all} gives bounded relative
moments of every fixed order for fixed $k$. For $n\geq2$, hold the Gaussian
probe and proposed minimum fixed.
Reducing the number of columns in the complementary draw from $n+k+1$
to $n+k-1$ and applying the likelihood correction increases the second
moment by a factor of at least
$\displaystyle{(n+k)(n+k+1)}/{[(k+1)(k+2)]}$
(Corollary~\ref{cor:matched-proposals}). At fixed $k$ this factor grows
quadratically in $n$. For $k=1$ the probability is $1-e^{-\epsilon^2/2}$
and requires no simulation given $Q$.

\subsection{Related results for Wishart minima}
\label{sec:related-methods}

Edelman~\cite{Edelman1988} gives an exact smallest-root law for the
square isotropic real ensemble. For general covariance, Wirtz and
Guhr~\cite{WirtzGuhr2013,WirtzGuhr2014} give the shifted gap integral
from which we start. Their Gaussian integral for the inverse square-root
determinant also appears in Wirtz~\cite[Sec.~4.1.2]{Wirtz2015Thesis}.
Wirtz et al.~\cite[Eqs.~(4.2)--(4.5)]{WirtzEtAl2015} carry the
real-vector calculation through for the white ensemble. In the square
real case we use the correlated integral to identify a random weight
whose mean and relative variance can both be analyzed explicitly.

Letwin and Polavarapu~\cite[Proposition~5.4]{LetwinPolavarapu2026} prove
that $p\geq c\epsilon$ for $n\geq2$ and sufficiently small $\epsilon$,
with absolute constants. H\"aggblom~\cite{Haggblom2026} studies the asymptotic coefficient
in a shrinking threshold window. Equations (1.9) and (7.5) there give
the concentration statistic and the Gaussian norm expectation used
below. An earlier inverse-tail calculation appears in
\cite[Sec.~9.1, Lemma~7]{HaggblomPhase2026}. Here the Gaussian norm
determines the entire finite-dimensional probability curve.

\begin{samepage}
Spectral samplers include the tridiagonal models of Dumitriu and
Edelman~\cite{DumitriuEdelman2002} and the recursive construction of
Dubbs et al.~\cite{DubbsEtAl2013}. For the white model, Jiang, Leder and
Xu~\cite[Sec.~2.4, Theorem~5]{JiangLederXu2017} use a smaller Wishart
spectrum in an importance sampler for the minimum. Their efficiency
results concern a diverging column-to-row ratio. We study fixed column
excess, and quantify the effect of retaining their first sampling step
in this regime. The complementary law used here has a precedent in
Edelman and Sutton's white density calculation~\cite[Lemma~3.1]{EdelmanSutton2005}.
Section~\ref{sec:rectangular} gives the construction for arbitrary positive
definite covariance and compares the corresponding sampling weights.
\par\end{samepage}

\section{An exact distributional representation}
\label{sec:representation}

Two orders of integration give complementary descriptions of the
survival probability. Integrating out a scalar normal variable leaves
the Gaussian radius used by the estimator. Integrating out the Gaussian
vector leaves a one-dimensional integral involving the spectrum.

Let $n\geq1$, let $A\in\mathbb R^{n\times n}$ have independent $N(0,1)$
entries, and let $M\in\mathbb R^{n\times n}$ be deterministic and invertible.
Write $d_1,\ldots,d_n$ for the singular values of $M$ and set
\begin{equation}
\label{eq:normalization}
 \Sigma=MM^\top,\qquad
 q_i=d_i^{-2},\qquad Q=\sum_{i=1}^nq_i
       =\|M^{-1}\|_{\mathrm F}^2,\qquad w_i=\frac{q_i}{Q}.
\end{equation}
The weights $w_i$ are positive and sum to one, and $Q=\tr(\Sigma^{-1})$.
For a threshold $\tau\geq0$, put $\epsilon=\tau\sqrt Q$ and define
\begin{equation}
\label{eq:target-probability}
 X=\sqrt Q\,s_{\min}(MA),\qquad
 p_w(\epsilon)=\mathbb P\{X\leq\epsilon\}.
\end{equation}
The event in \eqref{eq:target-probability} is $s_{\min}(MA)\leq\tau$.
Comparing profiles $w$ at fixed $\epsilon$ removes the overall scale $Q$.
\begin{theorem}[Gaussian-norm representation]
\label{thm:representation}
Let $g_1,\ldots,g_n$ be independent $N(0,1)$ random variables and let
\[
 R_w=\left(\sum_{i=1}^n w_i g_i^2\right)^{1/2}.
\]
For every $\epsilon\geq0$,
\begin{equation}
\label{eq:norm-survival}
 \mathbb P\{X>\epsilon\}
 =e^{-\epsilon^2/2}\,\mathbb E e^{-\epsilon R_w}.
\end{equation}
Equivalently, if $\xi$ is independent of $R_w$ and has exponential
distribution with rate one, then
\begin{equation}
\label{eq:scalar-sampler}
 X\ \stackrel{\mathrm d}{=}
 \sqrt{R_w^2+2\xi}-R_w
 =\frac{2\xi}{\sqrt{R_w^2+2\xi}+R_w}.
\end{equation}
The survival function also has the scalar integral representation
\begin{equation}
\label{eq:product-survival}
 \mathbb P\{X>\epsilon\}
 =e^{-\epsilon^2/2}\sqrt{\frac2\pi}
   \int_0^\infty e^{-u^2/2}
    \prod_{i=1}^n\left(1+\frac{\epsilon^2w_i}{u^2}\right)^{-1/2}\,du.
\end{equation}
\end{theorem}

The proof starts from the shifted Wishart gap integral of Wirtz and
Guhr~\cite[Eq.~(3.8)]{WirtzGuhr2014}. In the square real case the
determinant has exponent $-1/2$, so one real Gaussian vector suffices to
represent this factor, as in the paragraph following their Eq.~(B.18)
and in Wirtz~\cite[Sec.~4.1.2, following Eq.~(4.19)]{Wirtz2015Thesis}.
Integrating over the positive definite matrices first gives a multivariate
Cauchy density, from which the Gaussian-norm representation follows.
\begin{proof}
Put $W=MAA^\top M^\top$. With respect to Lebesgue measure on the independent
entries of a symmetric matrix, its density on $W>0$ is
\begin{equation}
\label{eq:wishart-density}
 C_\Sigma |W|^{-1/2}
       \exp\!\left(-\frac12\operatorname{tr}(\Sigma^{-1}W)\right),
 \qquad
 C_\Sigma=
 \frac{1}{2^{n^2/2}\Gamma_n(n/2)|\Sigma|^{n/2}},
\end{equation}
where $|\cdot|$ denotes the determinant and
\[
 \Gamma_n(a)=\pi^{n(n-1)/4}
       \prod_{j=1}^n\Gamma\!\left(a-\frac{j-1}{2}\right),
 \qquad a>\frac{n-1}{2}.
\]
We use the standard multivariate gamma normalization
of~\cite[Sec.~35.3]{DLMF}.

For $t\geq0$, translate $W=H+tI$ on the event $W>tI$. The Gaussian identity
\[
 |H+tI|^{-1/2}
  =(2\pi)^{-n/2}\int_{\mathbb R^n}
       \exp\!\left(-\frac12z^\top(H+tI)z\right)\,dz
\]
and Tonelli's theorem give
\begin{align}
\mathbb P\{\lambda_{\min}(W)>t\}
={}&e^{-tQ/2}C_\Sigma(2\pi)^{-n/2}
   \int_{\mathbb R^n}e^{-t\|z\|^2/2}
\nonumber\\[-1mm]
&\hspace{13mm}\times
   \left[\int_{H>0}
       e^{-\operatorname{tr}[(\Sigma^{-1}+zz^\top)H]/2}\,dH\right]dz.
\label{eq:shifted-gap}
\end{align}
The multivariate gamma integral with shape $(n+1)/2$ gives
\begin{equation}
\label{eq:cone-integral}
 \int_{H>0}e^{-\operatorname{tr}[(\Sigma^{-1}+zz^\top)H]/2}\,dH
 =2^{n(n+1)/2}\Gamma_n((n+1)/2)
   |\Sigma^{-1}+zz^\top|^{-(n+1)/2}.
\end{equation}
The matrix determinant lemma gives
$|\Sigma^{-1}+zz^\top|=|\Sigma|^{-1}(1+z^\top\Sigma z)$, while
the gamma factors telescope to
\[
 \frac{\Gamma_n((n+1)/2)}{\Gamma_n(n/2)}
   =\frac{\Gamma((n+1)/2)}{\sqrt\pi}.
\]
After collecting constants in \eqref{eq:shifted-gap}, the integral over
$z$ is the expectation of $e^{-t\|z\|^2/2}$ under the density
\begin{equation}
\label{eq:cauchy-density}
 \frac{\Gamma((n+1)/2)}{\pi^{(n+1)/2}}
       |\Sigma|^{1/2}(1+z^\top\Sigma z)^{-(n+1)/2}.
\end{equation}
This is the multivariate Cauchy law of
$Z=\Sigma^{-1/2}g/|u|$, where $g\sim N(0,I_n)$ and $u\sim N(0,1)$
are independent. Thus
\begin{equation}
\label{eq:cauchy-gap}
 \mathbb P\{\lambda_{\min}(W)>t\}
 =e^{-tQ/2}\,
   \mathbb E\exp\!\left(-\frac{t\,g^\top\Sigma^{-1}g}{2u^2}\right).
\end{equation}

To integrate out $u$, we use, for $a\geq0$,
\begin{equation}
\label{eq:inverse-normal-integral}
 \mathbb E\exp\!\left(-\frac{a^2}{2u^2}\right)=e^{-a}.
\end{equation}
For completeness, let
$J(a)=\int_0^\infty\exp(-u^2/2-a^2/(2u^2))\,du$.
For $a>0$, differentiation under the integral followed by the substitution
$v=a/u$ yields $J'(a)=-J(a)$. Dominated convergence at $a=0$ gives
$J(0)=\sqrt{\pi/2}$, proving~\eqref{eq:inverse-normal-integral}.
By orthogonal invariance of $g$,
$g^\top\Sigma^{-1}g\stackrel{\mathrm d}{=}Q R_w^2$.
Taking $t=\epsilon^2/Q$ in~\eqref{eq:cauchy-gap} and applying
\eqref{eq:inverse-normal-integral} proves~\eqref{eq:norm-survival}.

Alternatively, integrate $g$ in~\eqref{eq:cauchy-gap} first. Conditional on
$u$, its independent coordinates in an eigenbasis of $\Sigma^{-1}$ give
the product in~\eqref{eq:product-survival}. Integration against the
half-normal density of $|u|$ proves that formula.

Finally, conditional on $R_w$, $\sqrt{R_w^2+2\xi}-R_w$ exceeds
$\epsilon\geq0$ exactly when
$\xi>\epsilon R_w+\epsilon^2/2$. Its conditional survival is therefore
$e^{-\epsilon R_w-\epsilon^2/2}$. Taking expectations and rationalizing the
square-root difference proves~\eqref{eq:scalar-sampler}.
\end{proof}

In the coupling \eqref{eq:scalar-sampler}, the normalized minimum
conditional on $R_w$ has the linear failure rate law~\cite{Bain1974}.
For $x\geq0$ its conditional survival probability is
$\exp(-xR_w-x^2/2)$. In particular, computing the conditional probability
of the lower tail requires only the radius. Since $B^\top B=\Sigma^{-1}$,
orthogonal invariance gives
\begin{equation}\label{eq:inverse-radius}
 R_w\ \stackrel{\mathrm d}{=}\ \frac{\|Bg\|_2}{\|B\|_F}.
\end{equation}
Taking the complement in \eqref{eq:norm-survival} and substituting
$\epsilon=\tau\sqrt Q$ establishes the unbiasedness assertion in
Theorem~\ref{thm:square}.

\begin{remark}[Classical matrix-function form]
\label{rem:matrix-psi}
For $\epsilon>0$, put $D=\Sigma^{-1}/Q$ and
$Z_\epsilon=(\epsilon^2/2)D$. In the convention
of~\cite[Eq.~35.6.2]{DLMF}, the same survival function is
\begin{equation}
\label{eq:matrix-psi}
 \mathbb P\{X>\epsilon\}
 =e^{-\epsilon^2/2}\frac{\Gamma((n+1)/2)}{\sqrt\pi}
   |Z_\epsilon|^{n/2}
   \Psi_n\!\left(\frac{n+1}{2};n+\frac12;Z_\epsilon\right).
\end{equation}
Indeed, substituting $W=t(I+H)$, $t=\epsilon^2/Q$, into the Wishart
density yields the defining matrix-$\Psi$ integral with
$a=(n+1)/2$ and $b=n+1/2$. Its argument is positive definite, and
$a>(n-1)/2$, as required. The multivariate gamma ratio telescopes as in
the proof above. At $n=1$ the formula reduces to
$\operatorname{erfc}(\epsilon/\sqrt2)$. Continuity gives the value at zero. The finite Jack-polynomial
sum of Edelman and Koev~\cite[Theorem~4.1, Eq.~(4.2)]{EdelmanKoev2014}
requires a nonnegative integer determinant exponent. The square real
exponent is $-1/2$.
\end{remark}

\section{Anisotropy ordering and the small-threshold coefficient}
\label{sec:ordering}

The mean radius plays two roles. It is the slope of the lower-tail
probability at zero, and it determines the worst relative variance of the
estimator at a given profile. We first examine how the probability changes
when the normalized inverse eigenvalues become more concentrated.

The right sides of~\eqref{eq:norm-survival} and~\eqref{eq:scalar-sampler}
define a probability law for every weight vector in the closed simplex
\[
 \Delta_{n-1}=\{w\in[0,1]^n:\textstyle\sum_i w_i=1\}.
\]
Let $X_w$ have this law and retain the notation
$p_w(\epsilon)=\mathbb P\{X_w\leq\epsilon\}$. For positive weights,
$X_w$ has the law of the normalized matrix minimum. Boundary profiles
arise as limits of positive profiles. Indeed, coupling all radii with the
same Gaussian vector gives continuity in $w$ by bounded convergence in
\eqref{eq:norm-survival}.

For $w,v\in\Delta_{n-1}$, write $w\succeq v$ when $w$ majorizes $v$. Equivalently, after
arranging both vectors in decreasing order, we require
$\sum_{i=1}^k w_i\geq\sum_{i=1}^k v_i$ for $1\leq k<n$.
Thus larger vectors in this order have more concentrated inverse-square
weights.

We use the classical majorization criterion for symmetric concave
functions~\cite{MarshallWalkupWets1967}. Perlman~\cite{Perlman1996}
compares Wishart probabilities under majorization of the logarithms of
the covariance eigenvalues. Here we fix the trace of the precision
matrix and compare its normalized eigenvalues.

\begin{theorem}[Finite-dimensional anisotropy ordering]
\label{thm:ordering}
For every fixed $\epsilon\geq0$, the function
$w\mapsto p_w(\epsilon)$ is Schur-concave on $\Delta_{n-1}$.
Equivalently, if $w\succeq v$, then
\[
 p_w(\epsilon)\leq p_v(\epsilon)\quad(\epsilon\geq0),
 \qquad\text{or }\quad X_w\geq_{\mathrm{st}}X_v.
\]
In particular, with $\bar w=(1/n,\ldots,1/n)$,
\begin{equation}
\label{eq:extremal-cdf}
 \operatorname{erf}(\epsilon/\sqrt2)
 \leq p_w(\epsilon)\leq p_{\bar w}(\epsilon).
\end{equation}
The lower extreme is the half-normal law corresponding to
$w=(1,0,\ldots,0)$. For $n>1$, positive profiles approach this extremum.
\end{theorem}
\begin{proof}
Fix $u>0$ and $\epsilon\geq0$. The symmetric function
\[
 w\longmapsto\sum_i\log\!\left(1+\frac{\epsilon^2w_i}{u^2}\right)
\]
is Schur-concave by concavity of its scalar summands and the
classical symmetric-concavity criterion~\cite{MarshallWalkupWets1967}.
Applying the
decreasing function $x\mapsto e^{-x/2}$ reverses the inequality, so the
product in~\eqref{eq:product-survival} is Schur-convex.
Integration preserves this order for the survival function. Taking its
complement proves the asserted Schur-concavity. Every $w\in\Delta_{n-1}$ satisfies
$(1,0,\ldots,0)\succeq w\succeq\bar w$.
For the first of these vectors, $R_w=|g_1|$ and completing the square gives
\[
 e^{-\epsilon^2/2}\mathbb E e^{-\epsilon|g_1|}
 =\sqrt{\frac2\pi}\int_\epsilon^\infty e^{-s^2/2}\,ds.
\]
This identifies the lower extreme in~\eqref{eq:extremal-cdf}.
Continuity supplies the assertion about positive profiles.
\end{proof}

\begin{remark}
The order concerns the normalized variable $\sqrt Q\,s_{\min}(MA)$.
At a common physical threshold $\tau$, the normalized argument is
$\tau\sqrt Q$ for each matrix. When the scales differ, this change of
argument must be included in the comparison.
\end{remark}
\begin{corollary}[Small-threshold coefficient]
\label{cor:small-threshold}
For $n\geq1$ and $w\in\Delta_{n-1}$,
\begin{equation}
\label{eq:small-threshold}
 p_w(\epsilon)=\epsilon\,\mathbb E R_w+O(\epsilon^3)
 \quad\text{as }\epsilon\downarrow0,
 \qquad
 \sqrt{\frac2\pi}\leq\mathbb E R_w\leq1.
\end{equation}
The remainder bound is uniform in $n$ and $w$.
The function $w\mapsto\mathbb E R_w$ is Schur-concave.
\end{corollary}
\begin{proof}
Set $x=\epsilon R_w+\epsilon^2/2$. Taylor's inequality gives
$0\leq 1-e^{-x}-x+x^2/2\leq x^3/6$. Since $\mathbb E R_w^2=1$,
\[
 \mathbb E(x-x^2/2)=\epsilon\,\mathbb E R_w
 -\tfrac12\epsilon^3\mathbb E R_w-\tfrac18\epsilon^4.
\]
Convexity gives $R_w^3\leq\sum_iw_i|g_i|^3$. Thus
$\mathbb E x^3\leq\epsilon^3\mathbb E(R_w+1/2)^3=O(\epsilon^3)$
uniformly for $0<\epsilon\leq1$, which proves the expansion.
The upper bound is Cauchy--Schwarz. For the lower bound, the weighted
root-mean-square inequality gives
$R_w\geq\sum_iw_i|g_i|$, whose expectation is $\sqrt{2/\pi}$.
Dividing the ordering in Theorem~\ref{thm:ordering} by $\epsilon$ and
letting $\epsilon\downarrow0$ proves the final assertion.
\end{proof}

To compare this slope with the spherical coefficient of
H\"aggblom~\cite[Eq.~(7.5)]{Haggblom2026}, put
$C=M^{-1}/\sqrt Q$ and let $U$ be uniform on $S^{n-1}$. In the notation
$\Theta_n(C)=\sqrt n\,\mathbb E\|C^\top U\|_2$, Gaussian polar decomposition
gives the exact finite-dimensional conversion
\[
 \mathbb E R_w
 =\frac{\mathbb E\|g\|_2}{\sqrt n}\,\Theta_n(C)
 =\sqrt{\frac{2}{n}}\,
   \frac{\Gamma((n+1)/2)}{\Gamma(n/2)}\,\Theta_n(C).
\]
Here $\|C^\top g\|_2$ has the law of $R_w$ by orthogonal invariance,
and $\|g\|_2$ is independent of its direction. The prefactor tends to one
as $n\to\infty$.

\section{Relative variance and the choice of conditioning}
\label{sec:variance}

For a random variable $V$ of finite positive mean write
$\RV(V)=\Var(V)/(\E V)^2$, allowing infinite variance. In the coupling
\eqref{eq:scalar-sampler}, the conditional probability of the event
$X_w\leq\epsilon$ given $R_w$ is
\begin{equation}\label{eq:probability-weight}
 Y_{w,\epsilon}=1-e^{-\epsilon R_w-\epsilon^2/2}.
\end{equation}
This is the weight in \eqref{eq:factor-weight} expressed in terms of
the covariance profile. Its worst relative variance occurs in the limit
of increasingly rare events.

\begin{theorem}[Sharp relative variance]\label{thm:variance}
For $w\in\Delta_{n-1}$, the function
$\epsilon\mapsto\RV(Y_{w,\epsilon})$ is nonincreasing on $(0,\infty)$.
Writing $w_*=\max_i w_i$, we have
\begin{equation}\label{eq:rare-relative-variance}
 \sup_{\epsilon>0}\RV(Y_{w,\epsilon})
 =\lim_{\epsilon\downarrow0}\RV(Y_{w,\epsilon})
 =\frac{1}{(\E R_w)^2}-1
 \leq\min\{\pi/2-1,w_*\}.
\end{equation}
For every fixed $n\geq1$ the supremum over strictly positive profiles
and positive thresholds is $\pi/2-1$.
\end{theorem}

\subsection{From the mixing radius to the relative variance}

The comparison between thresholds holds for any nonnegative mixing
radius. The key observation is that increasing the threshold applies
an increasing concave function to the previous weight. The following
coefficient-of-variation inequality is a consequence of the implication
from star order to convex order after normalization by the mean
\cite[Theorem~8(1)]{Lariviere2002}, attributed there to Shaked and
Shanthikumar~\cite[Theorem~3.C.4]{ShakedShanthikumar1994}. We give a
direct proof.

\begin{lemma}
\label{lem:relative-second-moment}
Suppose that $V>0$ almost surely and $\mathbb E V^2<\infty$.
Let $f:(0,\infty)\to[0,\infty)$ be finite-valued and nondecreasing,
with $f(x)/x$ nonincreasing and $\mathbb E f(V)>0$. Then
\begin{equation}
\label{eq:second-moment-comparison}
 \frac{\mathbb E[f(V)^2]}{[\mathbb E f(V)]^2}
 \leq\frac{\mathbb E V^2}{(\mathbb E V)^2}.
\end{equation}
\end{lemma}
\begin{proof}
The assumptions imply $f(x)\leq f(1)\max\{1,x\}$, so the moments below
are finite. On the law of $V$, introduce the size-biased probability
measure $d\mu=V\,d\mathbb P/\mathbb E V$ and put $r(x)=f(x)/x$.
Oppositely monotone functions have nonpositive covariance, as follows by
expanding the expectation of
$(h(V)-h(V'))(k(V)-k(V'))\leq0$ for independent copies under $\mu$.
Applying this observation to $(r,f)$ and $(r,x\mapsto x)$ gives
\[
 \mathbb E[f(V)^2]
 \leq\frac{\mathbb E f(V)\,\mathbb E[Vf(V)]}{\mathbb E V}
 \leq\frac{[\mathbb E f(V)]^2\mathbb E V^2}{(\mathbb E V)^2}.
\]
Dividing by $(\mathbb E f(V))^2$ gives
\eqref{eq:second-moment-comparison}.
\end{proof}

\begin{proposition}[Threshold monotonicity for a general mixing law]
\label{cor:threshold-variance-monotonicity}
Suppose $R\geq0$ and $0<\E R<\infty$. Put
$H_t=1-\exp(-tR-t^2/2)$ and $V_R(t)=\Var(H_t)/(\E H_t)^2$.
Then $V_R$ is nonincreasing on $(0,\infty)$ and
\[
  \sup_{t>0}V_R(t)=\lim_{t\downarrow0}V_R(t)
  =\frac{\E R^2}{(\E R)^2}-1,
\]
with value $+\infty$ when $\E R^2=\infty$. In particular, relative
variance is bounded uniformly in $t$ precisely when $R$ has a finite
second moment.
\end{proposition}
\begin{proof}
For $0<s<t$ the weights satisfy $H_t=F(H_s)$ with
\[
 F(y)=1-\exp\{-t(t-s)/2\}(1-y)^{t/s},\qquad 0\leq y\leq1 .
\]
This function is nondecreasing and concave with $F(0)\geq0$. Extending it
constantly on $[1,\infty)$ preserves these properties. In particular
$F(y)/y$ is nonincreasing for $y>0$. As $0<H_s<1$ almost surely,
Lemma~\ref{lem:relative-second-moment} gives $V_R(t)\leq V_R(s)$.
For $0<t\leq1$ one has $H_t/t\leq R+1/2$ and $H_t/t\to R$ almost surely
as $t\downarrow0$. Dominated convergence gives $\E H_t/t\to\E R$. When
$\E R^2<\infty$ it also gives $H_t/t\to R$ in $L^2$, hence $\E H_t^2/t^2\to\E R^2$. If $\E R^2=\infty$,
Fatou's lemma gives divergence of the latter quotient.
\end{proof}

\begin{proof}[Proof of Theorem~\ref{thm:variance}]
Apply Proposition~\ref{cor:threshold-variance-monotonicity} with
$R=R_w$. Since $\E R_w^2=1$, the supremum is $(\E R_w)^{-2}-1$.
The lower bound in \eqref{eq:small-threshold} gives the universal
constant. The underlying Gaussian moment comparison is also the
$p=2$, $q=1$ case of Lata{\l}a and
Oleszkiewicz~\cite[Corollary~3]{LatalaOleszkiewicz1999}.

For the bound in terms of $w_*$, Gaussian integration by parts applied
to $g_iR_w$ gives
\[
 \E R_w^3=\sum_i w_i\E[g_i^2R_w]
 =\E R_w+\E\!\left[\frac{\sum_i w_i^2g_i^2}{R_w}\right]
 \leq (1+w_*)\E R_w .
\]
One may first replace $R_w$ in $g_iR_w$ by $\sqrt{R_w^2+\eta}$
and let $\eta\downarrow0$. The derivative term
$w_i g_i^2/\sqrt{R_w^2+\eta}$ is bounded by $R_w$, so dominated
convergence applies. By Cauchy--Schwarz,
\[
 1=(\E R_w^2)^2\leq\E R_w\,\E R_w^3\leq(1+w_*)(\E R_w)^2.
\]
This proves the second bound.

When $n=1$, $R_w=|g_1|$, and the limit is $\pi/2-1$.
For fixed $n>1$, take positive vectors tending to $(1,0,\ldots,0)$.
Under a common Gaussian coupling, their $R_w$ converge in $L^2$ to
$|g_1|$. The inequality $(\sqrt a-\sqrt b)^2\leq|a-b|$ bounds the
expected squared difference by the $\ell^1$ distance between the weights.
Thus $\mathbb E R_w\to\sqrt{2/\pi}$. First choosing the profile and then
letting the threshold decrease proves the claimed supremum.
\end{proof}

\begin{proof}[Completion of the proof of Theorem~\ref{thm:square}]
The identity \eqref{eq:inverse-radius} gives equality in law between
each summand in \eqref{eq:factor-weight} and $Y_{w,\epsilon}$.
The summands have mean $p$ and are independent. Thus the relative
mean square error of their average is $\RV(Y_{w,\epsilon})/N$.
Every strictly positive profile occurs for
$M=\operatorname{diag}(w_1^{-1/2},\ldots,w_n^{-1/2})$, for which $Q=1$.
The bound and sharpness follow from Theorem~\ref{thm:variance}.
\end{proof}

The universal constant concerns this particular weight. At a given
profile the error can be much smaller. For example, $w_*=1/n$ for
identity covariance. Section~\ref{sec:profile} gives a finer bound when
a second trace is available.

\subsection{Two ways to condition the same integral}
\label{sec:conditioning}

The conditional expectation in \eqref{eq:probability-weight} removes
the exponential variable from \eqref{eq:scalar-sampler}. To see why the
choice of conditioning matters, return one step further to the Cauchy
integral \eqref{eq:cauchy-gap}. Let $U\sim N(0,1)$ be independent of
$R_w$. For $\epsilon>0$ the integral gives the unbiased weight
\begin{equation}\label{eq:raw-weight}
 D_\epsilon=1-\exp\!\left\{-\frac{\epsilon^2}{2}
                    \left(1+\frac{R_w^2}{U^2}\right)\right\}.
\end{equation}
Integrating out $U$ gives $\E[D_\epsilon\mid R_w]=Y_{w,\epsilon}$ by
\eqref{eq:inverse-normal-integral}. Integrating out the Gaussian vector
instead gives the scalar weight
\begin{equation}\label{eq:scalar-weight}
 J_\epsilon=\E[D_\epsilon\mid U]
   =1-e^{-\epsilon^2/2}
        \prod_{i=1}^n(1+\epsilon^2w_i/U^2)^{-1/2}.
\end{equation}
Both conditional expectations reduce variance, but their behavior
near zero differs. We have $Y_{w,\epsilon}/\epsilon\to R_w$ in mean
square. On $0<|U|\leq\epsilon$ the
product in~\eqref{eq:scalar-weight} is at most $1/\sqrt2$, since
$\prod_i(1+\epsilon^2w_i/U^2)\geq1+\epsilon^2/U^2$.
Thus $J_\epsilon$ stays bounded away from zero on a set of probability
of order $\epsilon$.

\begin{proposition}[Effect of the conditioning variable]
\label{prop:conditioning}
Put $p=p_w(\epsilon)$ and let $R_w'$ be an independent copy of $R_w$.
Uniformly in $n$ and $w\in\Delta_{n-1}$, as $\epsilon\downarrow0$,
\begin{align}
 \RV(D_\epsilon)&=\frac{2-\sqrt2}{p}-1+O(p),\label{eq:raw-cost}\\
 \RV(J_\epsilon)&=\frac{c_w}{p}-1+O(p),\qquad
 c_w=2-\frac{\E\sqrt{R_w^2+(R_w')^2}}{\E R_w}.\label{eq:scalar-cost}
\end{align}
The coefficient satisfies $2-\pi/2\leq c_w\leq 2-\sqrt2$.
\end{proposition}
\begin{proof}
Squaring $1-D_\epsilon$ replaces $\epsilon$ by $\sqrt2\epsilon$.
Squaring $1-J_\epsilon$ also duplicates the profile, with half the
weight assigned to each copy. Thus, writing $v=(w/2,w/2)$,
\begin{equation}\label{eq:comparison-moments}
 \E D_\epsilon^2=2p-p_w(\sqrt2\epsilon),\qquad
 \E J_\epsilon^2=2p-p_v(\sqrt2\epsilon).
\end{equation}
The radius $R_v$ has the law of $S/\sqrt2$, where
$S=\sqrt{R_w^2+(R_w')^2}$. By Corollary~\ref{cor:small-threshold},
$p=\epsilon\E R_w+O(\epsilon^3)$ with $\E R_w\geq\sqrt{2/\pi}$.
In particular $p$ and $\epsilon$ are uniformly comparable near zero.
Applying the same expansion to both terms on the right of
\eqref{eq:comparison-moments} gives the two estimates after division
by $p^2$ and subtraction of one.

The inequality $S\geq(R_w+R_w')/\sqrt2$ gives the upper bound on $c_w$.
For the other direction, write the Gaussian pairs defining the two radii
as $(g_i,g_i')=\rho_i(\cos\theta_i,\sin\theta_i)$. Conditional on the
$\rho_i$, the angles are independent and uniform on $[0,2\pi)$.
Since $S^2=\sum_i w_i\rho_i^2$, put $a_i=w_i\rho_i^2/S^2$ on the
event $S>0$, which has probability one. Concavity gives
\[
 \frac{R_w}{S}=\sqrt{\sum_i a_i\cos^2\theta_i}
 \geq\sum_i a_i|\cos\theta_i|.
\]
Taking conditional expectations gives $\E R_w\geq(2/\pi)\E S$.
\end{proof}

For independent averages of either $D_\epsilon$ or $J_\epsilon$,
the number of samples needed at fixed relative root mean square
accuracy is therefore of order $1/p$. The comparison concerns direct
sampling of \eqref{eq:raw-weight} and \eqref{eq:scalar-weight}.
The same scalar integral is useful for deterministic quadrature
(Section~\ref{sec:positive-quadrature}).

The sharp constant in Theorem~\ref{thm:square} concerns the stated
weight. Further conditioning can reduce its variance. Write
$g=\chi_n V$ with independent length $\chi_n$ and uniform direction
$V$ on the unit sphere, and put $a=\|BV\|_2/\sqrt Q$. Integrating the length gives
$Y^\circ_\epsilon=1-e^{-\epsilon^2/2}\E_{\chi_n}e^{-\epsilon a\chi_n}$.
As a function of $a$ this is increasing and concave, so
Lemma~\ref{lem:relative-second-moment} gives
\[
 \sup_{\epsilon>0}\RV(Y^\circ_\epsilon)=\RV(a)
 =\frac{(\E\chi_n)^2}{n(\E R_w)^2}-1 .
\]
Indeed, $Y^\circ_\epsilon/\epsilon\to a\E\chi_n$ in $L^2$ by
conditional expectation, and $\E a^2=1/n$. At isotropy this variance
vanishes. The gain assumes exact evaluation of a scalar integral for
each distinct value of $a$.

\subsection{Other mixing laws and higher moments}

Proposition~\ref{cor:threshold-variance-monotonicity} gives a simple
criterion for a family of radii normalized by $\E R^2=1$. The relative
variance is bounded uniformly over the family and all thresholds if and
only if the mean radii have a common positive lower bound.

The quadratic term in the exponent admits a more general form. Let
$c:(0,\infty)\to(0,\infty)$ be nondecreasing with $c(t)\to0$ as
$t\downarrow0$, and put $K_t=1-\exp\{-tR-tc(t)\}$. Its relative
variance is also nonincreasing with supremum $\Var(R)/(\E R)^2$.
Indeed, for $0<s<t$ the same comparison applies with
$F(y)=1-\exp\{-t[c(t)-c(s)]\}(1-y)^{t/s}$.
The limit follows from $K_t/t\to R$ and $K_t/t\leq R+c(1)$ for
$0<t\leq1$, as in the proof above. The Wishart weight has $c(t)=t/2$.

\begin{corollary}[Higher normalized moments]\label{cor:higher-moments}
Under the assumptions of Proposition~\ref{cor:threshold-variance-monotonicity},
for each $s>1$ the ratio $\E H_t^s/(\E H_t)^s$ is nonincreasing in $t$
and has supremum $\E R^s/(\E R)^s$, possibly infinite. For the square
Wishart radius its sharp supremum over profiles and thresholds is
$\E|g_1|^s/(\E|g_1|)^s$ at every fixed dimension.
\end{corollary}
\begin{proof}
For the comparison $H_t=F(H_v)$ at $t>v$, put
$A=F(H_v)/\E F(H_v)$ and $B=H_v/\E H_v$.
Since $F(x)/x$ is nonincreasing, $A-B$ has mean zero and changes
sign at most once, from positive to negative, as $H_v$ increases.
Both $A$ and $B$ are nondecreasing functions of $H_v$. Hence the
secant slope $s\int_0^1(\theta A+(1-\theta)B)^{s-1}d\theta$ is
nondecreasing as well. Multiplying $A-B$ by this slope and taking
expectations gives $\E(A^s-B^s)\leq0$ because on the positive part the
slope is at most every value it takes on the negative part.
The limit at zero follows by dominated convergence or Fatou's lemma
as in the proposition. For a Gaussian radius, use the spherical
identity $\norm z_2=c^{-1}\int |v^\top z|\,d\sigma_S(v)$ with
$c=\int |v_1|\,d\sigma_S(v)$ and $\sigma_S$ uniform on the sphere.
Put $P=\operatorname{diag}(w_1,\ldots,w_n)$. Taking the $L^s$ norm in $g$ at $z=P^{1/2}g$ and using
Minkowski gives $\|R\|_s/\E R\leq \||g_1|\|_s/\E|g_1|$.
The Gaussian moment comparison also follows
from~\cite[Corollary~3]{LatalaOleszkiewicz1999} with $p=s$ and $q=1$.
Trace-one precisions approaching rank one give equality in the limit.
\end{proof}

\subsection{Observables governed by small singular values}
\label{sec:integrated-tail}

Some observables give increasing weight to smaller values of the
normalized minimum $X_w$. When their expectations are positive integrals
of its lower-tail probabilities, one Gaussian radius suffices to
condition the whole observable.
\begin{corollary}[Positive integrals of lower-tail weights]
\label{cor:integrated-tail}
Under the hypotheses of Proposition~\ref{cor:threshold-variance-monotonicity},
suppose $\E R^2<\infty$ and write $p_R(t)=\E H_t$. Let $\mu$ be a
nonnegative $\sigma$-finite Borel measure on $(0,\infty)$ satisfying
$0<m_\mu=\int p_R(t)\,\mu(dt)<\infty$. Using the same $R$ at every
threshold, set $Z_\mu=\int H_t\,\mu(dt)$. Then $\E Z_\mu=m_\mu$ and
\[
  \frac{\Var Z_\mu}{m_\mu^2}\leq\frac{\Var R}{(\E R)^2}.
\]
The right-hand side is the supremum over such $\mu$.
For the Wishart radius $R_w$ this gives
\begin{equation}\label{eq:integrated-tail-variance}
 \frac{\Var Z_\mu}{m_\mu^2}
 \leq\frac{1}{(\E R_w)^2}-1\leq\frac{\pi}{2}-1.
\end{equation}
\end{corollary}
\begin{proof}
Tonelli's theorem gives $\E Z_\mu=m_\mu$. By
Proposition~\ref{cor:threshold-variance-monotonicity},
$\|H_t\|_{L^2}\leq p_R(t)(\E R^2)^{1/2}/\E R$.
Cauchy--Schwarz and Tonelli therefore yield
\[
 \E Z_\mu^2=\iint \E[H_sH_t]\,\mu(ds)\,\mu(dt)
 \leq m_\mu^2\frac{\E R^2}{(\E R)^2}.
\]
Taking $\mu$ to be a point mass at $t$ and letting $t\downarrow0$
gives sharpness by the same proposition. Substitution of
$\E R_w^2=1$ and $\E R_w\geq\sqrt{2/\pi}$ gives
\eqref{eq:integrated-tail-variance}.
\end{proof}

In the coupling \eqref{eq:scalar-sampler}, $Z_\mu$ is the conditional
mean of $\mu([X_w,\infty))$ given $R_w$. Thus the corollary gives the
same relative root mean square guarantee for a prescribed integral as for
a single threshold. The bound assumes exact evaluation of the
conditional integral. Numerical integration introduces a separate error.

Inverse moments illustrate how conditioning changes the variance.
For $s>0$, Tonelli gives
\[
 \E X_w^{-s}=s\int_0^\infty p_w(t)t^{-s-1}\,dt .
\]
Since $p_w(t)\sim t\,\E R_w$ at zero by
Corollary~\ref{cor:small-threshold}, this mean is finite exactly when
$s<1$. For $1/2\leq s<1$, direct averages of independent draws of
$X_w^{-s}$ have infinite variance. Corollary~\ref{cor:integrated-tail}
with $\mu(dt)=s t^{-s-1}\,dt$ estimates the same moment with bounded
relative variance. Inverse-moment existence criteria for Laguerre
matrices are given in~\cite{Kumari2018}.

The Laplace transform of $X_w^2$ gives a second consequence. For $b>0$,
\[
 L_w(b)=\E e^{-bX_w^2}
       =\int_0^\infty 2bt\,e^{-bt^2}p_w(t)\,dt .
\]
The conditional weight has a closed form. With $a=1+2b$,
$z=r/\sqrt{2a}$ and $\operatorname{erfcx}(z)=e^{z^2}\operatorname{erfc}(z)$,
completing the square gives
\[
 \int_0^\infty 2bt\,e^{-bt^2}\bigl(1-e^{-rt-t^2/2}\bigr)\,dt
   =\frac{1+2b\sqrt{\pi}\,z\operatorname{erfcx}(z)}{a}.
\]
Direct sampling of $e^{-bX_w^2}$ has relative variance
$L_w(2b)/L_w(b)^2-1$. As $b\to\infty$ at fixed $w$,
$L_w(b)\sim \sqrt{\pi}\,\E R_w/(2\sqrt b)$ by the change of variable
$u=\sqrt b\,t$ and dominated convergence, using
$p_w(t)=O(\min\{t,1\})$ and \eqref{eq:small-threshold}.
The direct relative variance therefore grows as
$\sqrt{2b}/(\sqrt{\pi}\,\E R_w)$, while
\eqref{eq:integrated-tail-variance} holds for the conditional weight at
every $b>0$.

\section{Moment and probability bounds from the covariance profile}
\label{sec:profile}

The estimator can be evaluated without its covariance profile. Additional
information about the profile can nevertheless sharpen the error guarantee
or even give a deterministic approximation at a prescribed accuracy.
We first ask what the two traces $\tr(B^\top B)$ and $\tr((B^\top B)^2)$
reveal about the error. We then compare deterministic approximations
with and without the full spectrum, and conclude with simultaneous
bounds for the estimated probability curve.

\subsection{The mean radius and the second trace}
The sharp variance bound depends on $\E R_w$. This mean admits a lower
bound in terms of a single normalized trace. Put $B=M^{-1}$ and
$Q=\|B\|_F^2$, so that
\begin{equation}\label{eq:gram-statistic}
 s_2=\sum_i w_i^2
     =\tr\!\left[\left(B^\top B/Q\right)^2\right]
     =\frac{\|B^\top B\|_F^2}{\|B\|_F^4}.
\end{equation}
In the notation of H\"aggblom~\cite[Eq.~(1.9)]{Haggblom2026},
$s_2=\Delta_4(M)^2$ is the squared diffuseness statistic.
Its reciprocal $\nu=1/s_2$ is the participation ratio. It equals $n$ for
equal weights and approaches one when a single direction carries nearly
all the energy.
\begin{proposition}[Trace bound for the mean radius]\label{prop:trace-radius}
For every profile $w$ in the closed simplex, let $\nu=1/s_2$. Then
\[
  \E R_w\ \geq\ m(\nu)\ \geq\ e^{-s_2/4},\qquad
  m(a)=\sqrt{\frac{2}{a}}\,\frac{\Gamma((a+1)/2)}{\Gamma(a/2)} .
\]
Consequently the single-draw relative variance is at most
$\min\{\pi/2-1,m(\nu)^{-2}-1\}$, and in particular is at most
$e^{s_2/2}-1=s_2/2+O(s_2^2)$ as $s_2\downarrow0$.
\end{proposition}
\begin{proof}
Write $S=R_w^2$, $s_2=\sum_i w_i^2$, and $\nu=1/s_2$. To bound
$\E\sqrt S$, let $t>0$ and consider
\[
 h_t(x)=\frac{\log(1+2tx)}{x}=\int_0^{2t}\frac{du}{1+ux},
 \qquad h_t(0)=2t .
\]
The integral shows that $h_t$ is convex on $[0,\infty)$. Jensen's
inequality with weights $w_i$ gives
$\sum_i\log(1+2tw_i)=\sum_iw_i h_t(w_i)\geq h_t(s_2)$.
The Gaussian product formula therefore yields
\[
 \E e^{-tS}=\prod_i(1+2tw_i)^{-1/2}
 \leq (1+2t/\nu)^{-\nu/2}=\E e^{-tZ},
 \qquad Z\sim \chi^2_\nu/\nu .
\]
The same degrees of freedom follow by matching the first two moments of a
weighted sum of chi-squares, as in the Satterthwaite approximation
\cite{Satterthwaite1946,BodenhamAdams2016}. The comparison just proved is
one-sided for every $t>0$ and supplies an inequality for the mean radius.
Here the chi-square law is defined by its gamma density for any real
$\nu\geq1$. Integrating $1-\E e^{-tS}$ against
$t^{-3/2}\,dt/(2\sqrt\pi)$ gives $\E\sqrt S$ by Tonelli's theorem.
The comparison and the gamma moment thus give
\[
 \E R_w\geq \E\sqrt Z=m(\nu),
 \qquad m(a)=\sqrt{\frac2a}\,\frac{\Gamma((a+1)/2)}{\Gamma(a/2)}.
\]
Gamma recurrence implies
\[
 \log\frac{m(a+2)}{m(a)}
 =\frac12\log\!\left(1+\frac1{a(a+2)}\right)
 \leq\frac14\left(\frac1a-\frac1{a+2}\right).
\]
Sum at $a=\nu,\nu+2,\ldots$ and use $m(a)\to1$ by Stirling's formula.
It follows that $\E R_w\geq m(\nu)\geq e^{-s_2/4}$.

The variance estimate now follows from \eqref{eq:rare-relative-variance}.
For equal nonzero weights the Laplace comparison is an equality, and
the limiting relative variance in \eqref{eq:rare-relative-variance}
equals $m(\nu)^{-2}-1$.
\end{proof}

\subsection{Probability and moment envelopes}
\label{sec:concentration-approximation}
Set $p_{\mathrm c}(\epsilon)=1-\exp(-\epsilon-\epsilon^2/2)$.
This is the weight \eqref{eq:probability-weight} evaluated at radius one.
\begin{corollary}[Profile-free bounds on the first two moments]
\label{cor:profile-free-moments}
For every \(w\in\Delta_{n-1}\) and \(\epsilon>0\), let
\(Y=Y_{w,\epsilon}\) and \(h(\epsilon)=\operatorname{erf}(\epsilon/\sqrt2)\).
Then
\begin{equation}
 h(\epsilon)\leq p_w(\epsilon)=\E Y
 \leq (\E Y^2)^{1/2}\leq p_{\mathrm c}(\epsilon)
 \leq \sqrt{\pi/2}\,h(\epsilon).
 \label{eq:profile-free-moments}
\end{equation}
For every fixed \(w\), the ratio \((\E Y^2)^{1/2}/h(\epsilon)\)
tends to \(\sqrt{\pi/2}\) as \(\epsilon\downarrow0\).
\end{corollary}
\begin{proof}
The first inequality is~\eqref{eq:extremal-cdf}, and Cauchy--Schwarz
gives the bound on \(\E Y\). Put \(f(r)=1-e^{-\epsilon r-\epsilon^2/2}\).
For \(r=\sqrt z>0\), the derivative of \(f(\sqrt z)^2\) with respect to
\(z\) is \((f(r)/r)f'(r)\). Both factors are nonnegative and
nonincreasing because \(f\) is increasing and concave with \(f(0)\geq0\).
Thus \(z\mapsto f(\sqrt z)^2\) is concave, including at zero by
continuity. Since \(\E R_w^2=1\), Jensen's inequality gives
\(\E Y^2\leq f(1)^2=p_{\mathrm c}(\epsilon)^2\).
Both \(p_{\mathrm c}\) and \(h\) vanish at zero, and
\[
 \frac{p_{\mathrm c}'(\epsilon)}{h'(\epsilon)}
 =\sqrt{\pi/2}\,(1+\epsilon)e^{-\epsilon}
 \leq\sqrt{\pi/2}.
\]
Integration gives the final inequality. The \(L^2\) convergence
\(Y/\epsilon\to R_w\) used in~\eqref{eq:rare-relative-variance}
and the limit \(h(\epsilon)/\epsilon\to\sqrt{2/\pi}\) give the stated
sharp constant.
\end{proof}

When only $n$ and $\|M^{-1}\|_F$ are supplied, the extremal
profiles in \eqref{eq:extremal-cdf} give exact endpoints $L$ and $U$
for the range of probabilities, with the lower endpoint understood as a
limit for invertible factors. Their harmonic mean equalizes the endpoint
relative errors, so the smallest worst-case relative error of a
deterministic estimate is $(U-L)/(U+L)$. By
\eqref{eq:small-threshold}, as $\epsilon\downarrow0$ this error tends to
\[
 \frac{m(n)-\sqrt{2/\pi}}{m(n)+\sqrt{2/\pi}},
 \qquad m(n)=\frac{\E\chi_n}{\sqrt n}
 =\sqrt{\frac{2}{n}}\,
 \frac{\Gamma((n+1)/2)}{\Gamma(n/2)} .
\]
Here $\chi_n$ is the Euclidean norm of a standard Gaussian vector in
dimension $n$.

With a second trace, the same radius-one approximation admits both
absolute and relative error bounds.

\begin{proposition}[Approximation by the weight at radius one]
\label{prop:radius-bracket}
For every $w\in\Delta_{n-1}$ and $\epsilon>0$,
\begin{equation}\label{eq:concentration-gap}
 0\leq p_{\mathrm c}(\epsilon)-p_w(\epsilon)
 \leq \epsilon e^{-\epsilon^2/2}(1-\E R_w)
 \leq \tfrac14\epsilon e^{-\epsilon^2/2}s_2 .
\end{equation}
Moreover,
\[
 e^{-s_2/4}p_{\mathrm c}(\epsilon)
 \leq (\E R_w)p_{\mathrm c}(\epsilon)\leq p_w(\epsilon)
 \leq p_{\mathrm c}(\epsilon).
\]
\end{proposition}

\begin{proof}
Put $a=e^{-\epsilon^2/2}$ and $F(x)=1-ae^{-\epsilon\sqrt{x}}$.
The function $a\epsilon\sqrt{x}-F(x)$ is concave on $[0,\infty)$.
Indeed, for $x>0$ its second derivative is
\[
 -\frac{a\epsilon}{4x^{3/2}}
 \bigl[1-(1+\epsilon\sqrt{x})e^{-\epsilon\sqrt{x}}\bigr]\leq0.
\]
With $S=R_w^2$ we have $\E S=1$, so Jensen's inequality gives
$p_{\mathrm c}-p_w\leq a\epsilon(1-\E R_w)$.
By Proposition~\ref{prop:trace-radius}, $1-\E R_w\leq 1-e^{-s_2/4}\leq s_2/4$.
The inequalities $e^{-y}\leq1-y+y^2/2$ for $y\geq0$ and
$e^{\epsilon^2/2}\geq1+\epsilon^2/2$ imply
$p_w\geq a\epsilon\E R_w$. Hence
$p_{\mathrm c}/p_w\leq 1/(\E R_w)\leq e^{s_2/4}$.
Corollary~\ref{cor:profile-free-moments} gives the upper bound.
\end{proof}

The harmonic mean of the endpoints of
$[e^{-s_2/4}p_{\mathrm c},p_{\mathrm c}]$ equalizes their relative
errors. Thus
\begin{equation}\label{eq:balanced-concentration}
 \widetilde p_{\mathrm c}(\epsilon)=\frac{2p_{\mathrm c}(\epsilon)}
 {1+\exp(s_2/4)},\qquad
 \left|\frac{\widetilde p_{\mathrm c}(\epsilon)}{p_w(\epsilon)}-1\right|
 \le \tanh(s_2/8).
\end{equation}

\subsection{A positive integral for spectral quadrature}\label{sec:positive-quadrature}

When the spectrum is known, the product in \eqref{eq:scalar-weight}
can be integrated directly. To keep the relative error under control
as $\epsilon$ decreases, subtract the rank-one contribution in
\eqref{eq:product-survival} and set $u=\epsilon v$. This gives
\begin{align}\label{eq:stable-cdf}
 p_w(\epsilon)
 &=\operatorname{erf}(\epsilon/\sqrt2)
   +\epsilon\sqrt{\frac2\pi}e^{-\epsilon^2/2}
      \int_0^\infty e^{-\epsilon^2v^2/2}D_w(v)\,dv,\\
 D_w(v)
 &=\frac{v}{\sqrt{1+v^2}}
       -\prod_{i=1}^n(1+w_i/v^2)^{-1/2}.\notag
\end{align}
Here $D_w(v)\geq0$, since
$\prod_i(1+w_i/v^2)\geq1+v^{-2}$. Its constant and $v^{-2}$ terms cancel,
so $D_w(v)=O(v^{-4})$ as $v\to\infty$. A small lower-tail probability is
therefore expressed as a sum of nonnegative terms.

Set $z=v^{-2}$ and
\[
 h_w(z)=\tfrac12\left[\log(1+z)-\sum_i\log(1+w_i z)\right]\leq0.
\]
Then $D_w(v)=(1+z)^{-1/2}(1-e^{h_w(z)})$.
The product representation also gives a threshold-uniform approximation
from finitely many spectral evaluations.

Approximate the integral in \eqref{eq:stable-cdf} on $[0,V]$ by the
composite midpoint rule with $K$ equal panels. An absolute integral error
$\eta$ gives relative probability error at most $\eta$, since the integral
is nonnegative and
\[
 \operatorname{erf}(\epsilon/\sqrt2)
 =\sqrt{2/\pi}\int_0^\epsilon e^{-u^2/2}\,du
 \geq \epsilon\sqrt{2/\pi}\,e^{-\epsilon^2/2}.
\]
To bound the tail, put $z=v^{-2}$. Then
\[
 0\leq D_w(v)\leq -h_w(z)
 \leq \tfrac12\bigl(z-\log(1+z)\bigr)\leq \tfrac14 z^2 .
\]
Write $D_w=a-b$, where $a(v)=v/\sqrt{1+v^2}$ and $b$ is the product in
\eqref{eq:stable-cdf}. Both increase from zero to one. Since $D_w\geq0$,
the derivative of $F(v)=e^{-\epsilon^2v^2/2}D_w(v)$ is bounded above
by $a'(v)$. Its positive variation is therefore at most one. As $F$
vanishes at both endpoints of $(0,\infty)$, its total variation is at
most two. On each panel the midpoint error is bounded by half the panel
width times the variation there. Adding the tail bound gives
\[
 \eta\leq \frac{V}{K}+\frac{1}{12V^3}.
\]
Taking $V=(3\delta)^{-1/3}$ and $K=\lceil 4V/(3\delta)\rceil$ therefore
guarantees relative error at most $\delta$. Each panel requires
$O(n)$ work for the product, giving the bound in Section~\ref{sec:other} with
the spectrum supplied and the error function counted at unit cost.

\subsection{Extremal profiles at a given second trace}

The positive kernel in \eqref{eq:stable-cdf} also determines the best
possible bounds from the dimension and the second trace alone.

\begin{proposition}[Sharp probability bounds from two traces]
\label{prop:two-trace-envelope}
Fix $n\geq1$ and $s\in[1/n,1]$. Among profiles in the closed simplex
with $\sum_iw_i^2=s$, the profiles $v^-$ and $v^+$ defined below minimize
and maximize $p_w(\epsilon)$ for every $\epsilon>0$. Thus
\begin{equation}\label{eq:two-trace-envelope}
 L=p_{v^-}(\epsilon)\leq p_w(\epsilon)\leq p_{v^+}(\epsilon)=U .
\end{equation}
For $n=1$ both profiles are $(1)$. For $n>1$ take
$v^+=(c,d,\ldots,d)$ with
\[
 c=\frac{1+\sqrt{(n-1)(ns-1)}}{n},\qquad d=\frac{1-c}{n-1}.
\]
If $1/s$ is an integer $k$, take $v^-$ uniform on $k$ coordinates and
zero on the others. Otherwise, with $k=\lfloor1/s\rfloor$, take
$v^-=(a,\ldots,a,b,0,\ldots,0)$, where $a$ occurs $k$ times and
\[
 a=\frac{1+\sqrt{((k+1)s-1)/k}}{k+1},\qquad b=1-ka .
\]
Both profiles coincide for $s=1/n$ and for $s=1$.
\end{proposition}
\begin{proof}
Fix $t>0$. Apply Theorem~1 and profiles (8)--(9) of
Berry and Sanders~\cite{BerrySanders2003} with $g(x)=x^2$ and
$f(x)=\log(1+2tx)$. Both vanish at zero and are respectively strictly
convex and strictly concave. As a function of $y=g'(x)=2x$, the
derivative $f'(x)=2t/(1+ty)$ is strictly convex. Thus
$\sum_i f(w_i)$ is minimized at $v^-$ and maximized at $v^+$.
Solving the sum and squared-sum constraints gives the profiles above.
With $2t=v^{-2}$, the product subtracted in $D_w(v)$ in
\eqref{eq:stable-cdf} equals $\exp[-\sum_i f(w_i)/2]$. Thus $D_w(v)$ is
minimized at $v^-$ and maximized at $v^+$ for each $v>0$. Integrating
against the positive kernel proves \eqref{eq:two-trace-envelope}.
Both endpoints are attained on the closed simplex, with zero weights
interpreted as in Section~\ref{sec:ordering}.
\end{proof}

The harmonic mean $2LU/(L+U)$ equalizes the relative errors at the two
endpoints. Its worst-case relative error $(U-L)/(U+L)$ is minimal among
estimates based only on $n$, $s$ and $\epsilon$, since both endpoints
are attainable on the closed simplex.

\subsection{Relative accuracy over the entire probability curve}
\label{sec:simultaneous}

A bound at one fixed threshold need not hold at a threshold chosen
after inspecting the sample. For a fixed matrix, use the same $N$ independent radii at every
$\epsilon>0$. Write $D_N(\epsilon)=\widehat p_N(\epsilon/\sqrt Q)/p_w(\epsilon)-1$
for the relative error at $\tau=\epsilon/\sqrt Q$ and
$Z_N=\sup_{\epsilon>0}|D_N(\epsilon)|$.

\begin{proposition}[Simultaneous relative accuracy]\label{prop:simultaneous}
For each $\epsilon,\delta>0$ and $0<\alpha<1$,
\begin{gather}
 \P\{|D_N(\epsilon)|>\delta\}
 \leq 2\exp\{-N\delta^2/(\pi w_*)\},\qquad
 \E Z_N^2\leq 2\pi^2 w_*/N,\label{eq:curve-moment}\\
 \P\!\left\{Z_N>\sqrt{\frac{w_*}{N}}\,
       \bigl(\pi\sqrt2+\sqrt{\pi\log(1/\alpha)}\bigr)\right\}
 \leq\alpha .\label{eq:curve-band}
\end{gather}
In particular, $N=\lceil\pi\delta^{-2}\log(2/\alpha)\rceil$ suffices
at a prescribed threshold with failure probability at most $\alpha$,
without knowledge of $w_*$.
\end{proposition}
\begin{proof}
Write $f_\epsilon(r)=1-e^{-\epsilon r-\epsilon^2/2}$. By
\eqref{eq:profile-free-moments},
$p_w(\epsilon)\geq\sqrt{2/\pi}\,\epsilon e^{-\epsilon^2/2}$,
so $0\leq f'_\epsilon(r)/p_w(\epsilon)\leq\sqrt{\pi/2}$ for $r\geq0$.
The radius is $\sqrt{w_*}$-Lipschitz. Thus $D_N(\epsilon)$ is
$\sqrt{\pi w_*/(2N)}$-Lipschitz in the $Nn$ Gaussian coordinates.
Gaussian concentration about the mean~\cite[Proposition~2.10]{Johnstone2011}
applied to both signs proves the first assertion.

Let $F_N,F$ be the empirical and true distribution functions of $R_w$.
Integrate $f'_\epsilon$ against the difference of the survival functions.
Since $\E[(F_N(t)-F(t))^2]=F(t)(1-F(t))/N$, Minkowski's integral
inequality gives
\[
 Z_N\leq\sqrt{\pi/2}\int_0^\infty |F_N(t)-F(t)|\,dt,\qquad
 \|Z_N\|_{L^2}\leq\sqrt{\frac{\pi}{2N}}
           \int_0^\infty\sqrt{F(t)(1-F(t))}\,dt .
\]
On either side of $\E R_w$, one-sided Gaussian concentration bounds
$F(t)(1-F(t))$ by $\exp\{-(t-\E R_w)^2/(2w_*)\}$. Integrating the
square root over $\R$ gives $\|Z_N\|_{L^2}\leq\pi\sqrt{2w_*/N}$.
By continuity it suffices to take the supremum over positive rational
thresholds. It preserves the common Lipschitz bound, so one-sided
concentration for $Z_N$ gives~\eqref{eq:curve-band}.
\end{proof}

Let $u$ denote the bound inside the event in~\eqref{eq:curve-band}.
For $u<1$, with probability at least $1-\alpha$, simultaneously for
all $\tau>0$,
\[
 \frac{\widehat p_N(\tau)}{1+u}\leq p_w(\tau\sqrt Q)
 \leq\min\!\left\{1,\frac{\widehat p_N(\tau)}{1-u}\right\}.
\]
The band covers thresholds selected after inspecting the curve.
Unbiasedness in Theorem~\ref{thm:square} concerns a prescribed
threshold. Any upper bound on $w_*$, including one, may be used in Proposition~\ref{prop:simultaneous}.

\section{Conditional law of the environment and the minimum}
\label{sec:conditional-sampling}

The weight in \eqref{eq:factor-weight} estimates how often the rare
event occurs. When the factor itself is random, we can also use this
weight to sample the factor and the minimum conditional on that event.

Let $\Theta$ have law $\Pi$ and let $\theta\mapsto M_\theta$ be a
measurable family of invertible real $n\times n$ matrices. Let $A$ be
square standard real Gaussian, independent of $\Theta$. Define
$B_\Theta=M_\Theta^{-1}$, $Q_\Theta=\|B_\Theta\|_F^2$ and
$X=\sqrt{Q_\Theta}\,s_{\min}(M_\Theta A)$. At a common normalized
threshold $\epsilon>0$, put $Y=Y_{B_\Theta}(\epsilon/\sqrt{Q_\Theta},g)$
with $g\sim N(0,I_n)$ independent of $\Theta$. Averaging
\eqref{eq:profile-free-moments} over $\Theta$ gives
\[
 \E Y^2\leq p_{\mathrm c}(\epsilon)^2
 \leq (\pi/2)h(\epsilon)^2\leq(\pi/2)(\E Y)^2 .
\]
Thus the bound in Theorem~\ref{thm:square} survives mixing at fixed
$\epsilon$. At fixed $\tau>0$, even in dimension one, let $B$ take
values $b$ and $1/b$ with probabilities $\eta$ and $1-\eta$, where
$0<\eta<1$. As $b\to\infty$, the weight converges in law to a
Bernoulli variable of mean $\eta$. Boundedness gives convergence of
its relative variance to $(1-\eta)/\eta$, which can be arbitrarily large.

We now use the same weight at fixed $\epsilon$ to sample
$(\Theta,X)$ conditional on $X\leq\epsilon$ by rejection from an
explicit change of measure. Rejection constructions for resampling with
intractable weights also appear in~\cite{SchmonEtAl2019}. Here a
profile-independent envelope bounds the expected number of proposals
even as the event probabilities vanish. The construction below additionally uses access to
individual rows of the inverse factor, with selection probabilities
proportional to their squared norms.

For fixed $B$ put $S_B(g)=\|Bg\|_2^2/\|B\|_F^2$, and define
\begin{equation}\label{eq:tangent-proposal}
 \begin{aligned}
 h_\epsilon(s)&=1-e^{-\epsilon\sqrt{s}-\epsilon^2/2},&
 p_{\mathrm c}(\epsilon)&=h_\epsilon(1),\\
 \lambda_\epsilon&=\frac{h_\epsilon'(1)}{h_\epsilon(1)},&
 q_\epsilon(s)&=1-\lambda_\epsilon+\lambda_\epsilon s.
 \end{aligned}
\end{equation}
Write $m_w=\E R_w$ for the mean normalized radius at profile $w$.
\begin{theorem}[Sampling the environment and the minimum in the lower tail]\label{thm:conditional-sampling}
On each proposal draw a new $\theta$ from $\Pi$. Given $B=B_\theta$,
draw $g$ with density $q_\epsilon(S_B(g))$ relative to standard
Gaussian measure. Accept the pair with probability
\[
 \frac{h_\epsilon(S_B(g))}{p_{\mathrm c}(\epsilon)q_\epsilon(S_B(g))}.
\]
Given an accepted pair $(\theta,g)$, draw $U\sim\mathrm{Unif}(0,1)$
independently. Set $\xi=-\log(1-Uh_\epsilon(S_B(g)))$ and
$R=\sqrt{S_B(g)}$. Return $\theta$ and the value
$2\xi/(\sqrt{R^2+2\xi}+R)$ in~\eqref{eq:scalar-sampler}.
Independent repetitions give independent draws from the law of
$(\Theta,X)$ given $X\leq\epsilon$.

At a fixed profile $w$, the acceptance probability $a_w(\epsilon)$ satisfies
\begin{equation}\label{eq:acceptance-profile}
 a_w(\epsilon)=\frac{p_w(\epsilon)}{p_{\mathrm c}(\epsilon)},\qquad
 \inf_{\epsilon>0} a_w(\epsilon)
 =\lim_{\epsilon\downarrow0}a_w(\epsilon)=m_w\geq\sqrt{2/\pi}.
\end{equation}
For a random profile the acceptance probability is the average of
$a_w(\epsilon)$ over $\Pi$. In particular, the expected number of
proposals per accepted draw is at most $\sqrt{\pi/2}$.
\end{theorem}
\begin{proof}
The function $h_\epsilon$ is increasing and concave on $[0,\infty)$.
Its tangent at one gives $h_\epsilon(s)\leq p_{\mathrm c}(\epsilon)q_\epsilon(s)$.
Since $\lambda_\epsilon=\epsilon/[2(e^{\epsilon+\epsilon^2/2}-1)]$
belongs to $(0,1/2]$ and $\E S_B(g)=1$ under standard Gaussian measure,
$q_\epsilon(S_B)$ is a probability density. Its component with density
$S_B$ can be sampled by size biasing a sum~\cite{ArratiaEtAl2019}.
Write $b_i^\top$ for the rows of $B$. Choose index $i$ with probability
$\|b_i\|_2^2/Q$ where $Q=\|B\|_F^2$, and put $v=b_i/\|b_i\|_2$.
The density ratio $(v^\top g)^2$ preserves the independent Gaussian
component in $v^\perp$. Along $v$ it gives a $\chi_3$ variate with an
independent equiprobable sign, since the standard normal density there
is multiplied by the square of the coordinate. Mixing these row laws
gives $S_B$. Hence the proposal uses an ordinary Gaussian with probability
$1-\lambda_\epsilon$ and this row-based draw otherwise.

Multiplying the proposal density by its acceptance probability leaves
accepted mass proportional to
$\Pi(d\theta)h_\epsilon(S_B(g))\,\phi(dg)$, where $\phi$ is standard
Gaussian measure. This is the usual rejection construction~\cite[Ch.~II]{Devroye1986}.
Under the original law in the coupling~\eqref{eq:scalar-sampler}, we have
\[
 \P(X\leq\epsilon\mid\Theta,g)=h_\epsilon(S_{B_\Theta}(g)).
\]
On this event the exponential variable is truncated at
$\epsilon\sqrt{S_B(g)}+\epsilon^2/2$.
The stated inverse transform samples that conditional law.

Integrating the accepted mass for a fixed profile yields $a_w=p_w/p_{\mathrm c}$.
Proposition~\ref{prop:radius-bracket} gives
$p_w\geq m_w p_{\mathrm c}$. Since $p_{\mathrm c}(\epsilon)/\epsilon\to1$,
Corollary~\ref{cor:small-threshold} gives both the limit and the universal
lower bound in \eqref{eq:acceptance-profile}. Independent proposals give
the asserted independent outputs.
\end{proof}

Let $C$ be the integrable cost of one proposal, including the environment
draw, any setup specific to it and row selection. For independent
attempts with acceptance probability $a$, the expected work through
acceptance is $\sum_{j\geq1}(1-a)^{j-1}\E C=\E C/a\leq\sqrt{\pi/2}\,\E C$.
Reaching attempt $j$ depends only on earlier attempts, so cost and
acceptance within an attempt may be dependent.

Thus the coefficient controlling acceptance also controls the worst
single-draw relative variance of the probability estimator. By
Proposition~\ref{cor:threshold-variance-monotonicity},
\[
 \sup_{\epsilon>0}\frac{\Var(Y_{w,\epsilon})}{p_w(\epsilon)^2}
 =\bigl(\inf_{\epsilon>0}a_w(\epsilon)\bigr)^{-2}-1.
\]
The constant $\sqrt{2/\pi}$ is sharp already in dimension one.

The envelope argument applies to any law $\rho$ of a nonnegative radius
$R$ with $\E R^2=1$. The normalized proposal is the mixture of $\rho$
and its squared-radius tilt $r^2\rho(dr)$, with respective weights
$1-\lambda_\epsilon$ and $\lambda_\epsilon$. Integrating the acceptance
probability gives $p_R(\epsilon)/p_{\mathrm c}(\epsilon)$, where
$p_R(\epsilon)=\E h_\epsilon(R^2)$. The proof of
Proposition~\ref{prop:radius-bracket} gives
$p_R(\epsilon)\geq (\E R)p_{\mathrm c}(\epsilon)$ using only
$\E R^2=1$. Since $p_R(\epsilon)/\epsilon\to\E R$, the sharp
acceptance infimum is $\E R$. Thus for normalized mixing laws a common
positive lower bound on the mean radius is equivalent both to bounded
relative variance and to acceptance bounded away from zero. Realizing
the proposal requires sampling the squared-radius tilt.

The rare-event limit describes both the distribution of $\Theta$ and
the position of the minimum within the interval $[0,\epsilon]$.
\begin{corollary}[Joint limit in the lower tail]\label{cor:conditional-depth}
Let $m_\theta=\E_g[\|B_\theta g\|_2/\|B_\theta\|_F]$ under the
original standard Gaussian law, and let $\Pi_*(d\theta)=m_\theta\Pi(d\theta)/\int m_\vartheta\Pi(d\vartheta)$.
In total variation,
\[
 d_{\mathrm{TV}}\!\left(
   \mathcal L(\Theta,X/\epsilon\mid X\leq\epsilon),\,
   \Pi_*\otimes\mathrm{Unif}(0,1)\right)=O(\epsilon^2)
 \qquad(\epsilon\downarrow0),
\]
with an absolute implied constant, uniformly over dimensions, covariance
profiles and laws of $\Theta$.
\end{corollary}
\begin{proof}
Write $R=\|B_\Theta g\|_2/\|B_\Theta\|_F$ for an independent standard Gaussian probe $g$. For fixed $\theta$, the density of $X$ at $x\geq0$ is
$f_\theta(x)=\E[(R+x)e^{-xR-x^2/2}\mid\Theta=\theta]$ by
\eqref{eq:norm-survival}. It satisfies $f_\theta(0)=m_\theta$ and
$f_\theta'(0)=1-\E[R^2\mid\Theta=\theta]=0$. The second derivative
of the integrand is $[(R+x)^3-3(R+x)]e^{-xR-x^2/2}$. Its absolute
expectation is bounded uniformly for $0\leq x\leq1$, since
$\E[R^3\mid\Theta=\theta]\leq\E|g_1|^3$ by the convexity argument
in Corollary~\ref{cor:small-threshold}. These bounds justify the
differentiations and give $f_\theta(x)=m_\theta+O(x^2)$ uniformly.
Relative to $\Pi(d\theta)\,du$ on $0<u<1$, the conditional density
is $f_\theta(\epsilon u)$ divided by its integral. The limiting
normalizer $\int m_\theta\Pi(d\theta)$ is at least $\sqrt{2/\pi}$.
Substitution and integration of the absolute error prove the claim.
\end{proof}

\section{Conditional estimation at the rectangular hard edge}
\label{sec:rectangular}

We return to probability estimation. Extra columns change the power
with which the lower-tail probability vanishes. The rectangular
estimator extracts that power explicitly, leaving a bounded correction
that depends on the other eigenvalues. Theorem~\ref{thm:rect-est}
describes the small-threshold limit. Changing the distribution of the
proposed minimum gives uniform bounds over all positive thresholds
(Corollary~\ref{cor:rect-all}).

Let $n\geq1$ and $k\geq0$ be integers, set $m=n+k$ and $d=k+1$,
and let $G$ have $n$ rows and $m$ columns of independent standard real
Gaussian entries. For an invertible $M$, put $P=(MM^\top)^{-1}$ and
$Q=\tr P$. Write
\[
 W=MGG^\top M^\top,\qquad X=\sqrt{Q\lambda_{\min}(W)},\qquad
 p_k(\epsilon)=\P\{X\leq\epsilon\}.
\]
We suppress the dependence on $P$ in $p_k$. The case $k=0$ recovers
the square probability $p_w$.

For a standard Gaussian vector $g$, set $z=M^{-\top}g$,
$R=\norm z_2/\sqrt Q$ and $u=[z]$, the unoriented line through $z$.
Since $M^{-1}$ and $M^{-\top}$ have the same singular values,
$R$ has the same law as in the square case. The covariance of $z$ is
$P$. Since the estimator uses $z$ only through its length and direction,
a supplied precision $P=LL^\top$ suffices. We may draw $z=Lg$ instead.

Choose an orthonormal frame $V$ for $u^\perp$ measurably, for example
by applying Gram--Schmidt to the first linearly independent set of
$n-1$ projected coordinate vectors in lexicographic order. Write
$q=u^\top Pu$ using either unit representative of $u$.
Set $P_u=V^\top PV$, so that $q+\tr P_u=Q$.
Given $g$, draw
\begin{equation}\label{eq:rect-H}
 H\sim\mathcal W_{n-1}(m+1,P_u^{-1}),
\end{equation}
where $\mathcal W_s(\nu,\Sigma)$ denotes the law of $YY^\top$, with $Y$
having $\nu$ independent $N_s(0,\Sigma)$ columns. For $x\geq0$ define
\begin{equation}\label{eq:rect-A}
 A_x =
 \begin{cases}
 e^{-x^2 q/(2Q)}\det(I-x^2 H^{-1}/Q),&H\succ (x^2/Q)I,\\
 0,&\text{otherwise}.
 \end{cases}
\end{equation}
At $n=1$ the matrix is empty, the matrix constraint is vacuous and
the determinant is one. An orthogonal change of frame preserves the law
of $A_x$ given $g$. In every dimension $0\leq A_x\leq1$.

\begin{theorem}[A nonnegative rectangular probability estimator]\label{thm:rect-est}
Let $T$ be independent of $(g,H)$ with distribution function $t^d$
on $[0,1]$. For every $\epsilon>0$ the weight
\begin{equation}\label{eq:rect-est}
 Z_\epsilon=\frac{\epsilon^d}{d!}R^d A_{\epsilon T}
\end{equation}
has mean $p_k(\epsilon)$. Write $\mu_j=\E R^j$ and
$m_j=\E|g_1|^j$. Uniformly over $n$ and positive definite $P$,
\begin{align}
 0\leq 1-\frac{d!\,p_k(\epsilon)}{\epsilon^d\mu_d}
 &\leq \frac{\max(1,d/2)}{d+2}\epsilon^2,\label{eq:rect-prob}\\
 \frac{\E Z_\epsilon^r}{p_k(\epsilon)^r}
 &=\frac{\mu_{dr}}{\mu_d^r}+O_{d,r}(\epsilon^2)
 \qquad(\epsilon\downarrow0,\ r\geq1).\label{eq:rect-lrv}
\end{align}
For every fixed $r\geq1$ the supremum of the limit in
\eqref{eq:rect-lrv} over covariance profiles is $m_{dr}/m_d^r$ at
each $n$. In particular the sharp worst-profile limiting relative variance is
\begin{equation}\label{eq:rect-c}
 \frac{\sqrt\pi\,\Gamma(d+1/2)}{\Gamma((d+1)/2)^2}-1 .
\end{equation}
\end{theorem}

The scalar $x=\epsilon T$ is the proposed value of the normalized
minimum within the target interval. Its density is proportional to
$x^{d-1}$, the power of $x$ in the density of $X$. The complementary
draw accounts for the constraint that the remaining eigenvalues exceed
$x^2/Q$. The next calculation explains both the choice of $m+1$ columns
in \eqref{eq:rect-H} and the appearance of $R^d$ in the weight.

\subsection{The probability integral and its normalization}

Let $\ell=\lambda_{\min}(W)$ and let $v$ be its eigenline, which
is well defined almost surely. With $V$ now an orthonormal frame
for $v^\perp$, write $L=V^\top WV\succ\ell I$. Use Lebesgue measure
on the independent entries of each symmetric matrix and let $\sigma$
be the image of uniform probability on the sphere under identification
of antipodal points. In these coordinates the volume element is
proportional to
\[
 \det(L-\ell I)\,d\ell\,dL\,d\sigma(v),
\]
with a constant depending only on $n$. To see this, work in a smooth
local frame at $\operatorname{diag}(\ell,L)$. An infinitesimal rotation
of the line by $z\in\R^{n-1}$ contributes $(\ell I-L)z$ to the
off-diagonal block. Variations in $\ell$ and $L$ contribute identity
blocks, so the derivative is block triangular. The absolute determinant
is the stated gap factor. Orthogonal invariance gives the same constant
in every chart. Repeated roots form a null set. This is the extreme-eigenpair
Jacobian of Hayakawa~\cite[Lemma~1, as corrected in the erratum]{Hayakawa1967}
restricted to the least root.
Hayakawa also separates the least root from a shifted and scaled residual
spectrum and its frame for general covariance~\cite[Sec.~5.3, p.~12]{Hayakawa1969}.
For the white model the same gap factor gives the complementary
Wishart law in~\cite[Lemma~3.1 and its proof]{EdelmanSutton2005}.

For comparison, Mourareau~\cite[Proposition~3.2.1]{Mourareau2016}
writes the white smallest-root density as a constrained determinant
expectation over a smaller Wishart matrix. Chen and
Dongarra~\cite[Lemma~3.3, Eqs.~(3.10)--(3.13)]{ChenDongarra2005} use the gap
factors to bound that density.

Put $a=(d-2)/2=(k-1)/2$. The Wishart density contributes
$(\det L)^a$ from the complementary block. Factoring the Jacobian as
\[
 \det(L-\ell I)=\det L\,\det(I-\ell L^{-1})
\]
leaves $(\det L)^{a+1}\exp\{-\tr(P_vL)/2\}$ as the matrix kernel.
Since $a+1=d/2$, this is the density kernel of
$\mathcal W_{n-1}(m+1,P_v^{-1})$. The residual determinant, ordering
constraint and exponential in $\ell$ give \eqref{eq:rect-A} at
$x=\sqrt{Q\ell}$.

The remaining density factors are $\ell^a(\det P)^{m/2}$ and the
normalizing factor $(\det P_v)^{-(m+1)/2}$ from the $L$ integral.
Now $\ell^a\,d\ell=2Q^{-d/2}x^{d-1}\,dx$, and the cofactor identity
$\det P_v=(\det P)v^\top P^{-1}v$ leaves the angular measure proportional to
\[
 Q^{-d/2}(\det P)^{-1/2}(v^\top P^{-1}v)^{-(n+d)/2}\,d\sigma(v).
\]
To identify this measure, write $z$ in polar coordinates under $N(0,P)$
and weight by $R^d$. Along the direction $v$ the radial integral is
\[
 \int_0^\infty r^{n+d-1}e^{-r^2v^\top P^{-1}v/2}\,dr
 =2^{(n+d)/2-1}\Gamma((n+d)/2)(v^\top P^{-1}v)^{-(n+d)/2}.
\]
This gives precisely the angular dependence above. Hence for some
$c_{n,d}>0$ depending only on $n,d$,

\begin{equation}\label{eq:rect-prob-integral}
 p_k(\epsilon)=c_{n,d}\int_0^\epsilon x^{d-1}\E[R^d A_x]\,dx .
\end{equation}

To determine the constant, first bound the error in replacing $A_x$
by one. Put
\[
 D=\frac{q}{2Q}+\frac{\tr H^{-1}}Q .
\]
On the support of \eqref{eq:rect-A}, the inequality
$1-\prod_j(1-t_j)\leq\sum_jt_j$ for $0\leq t_j\leq1$ gives
$1-A_x\leq x^2D$. Outside the support, $x^2\tr H^{-1}/Q\geq1$,
so the bound still holds. For each coordinate of the complementary
block,
\begin{equation}\label{eq:rect-inverse-diagonal}
 \frac{(P_u)_{ii}}{(H^{-1})_{ii}}\ \bigg|\ g
 \ \sim\ \chi^2_{d+2}.
\end{equation}
Indeed, the reciprocal diagonal entry is the squared length of
the corresponding Gaussian row after projecting off the other rows.
Conditional on the other rows, its Gaussian innovation has variance
$1/(P_u)_{ii}$ in each coordinate, and the residual dimension is
$(m+1)-(n-2)=d+2$. Consequently
\[
 \E[D\mid g]=\frac q{2Q}+\frac{\tr P_u}{dQ}\leq\max(1/2,1/d).
\]
Averaging at $x=\epsilon T$, where $\E T^2=d/(d+2)$, yields
\begin{equation}\label{eq:rect-deficit}
 0\leq1-\E[A_{\epsilon T}\mid g]
 \leq\frac{\max(1,d/2)}{d+2}\epsilon^2 .
\end{equation}

Equation~\eqref{eq:rect-prob-integral} now gives
$p_k(\epsilon)=(c_{n,d}/d)\epsilon^d\mu_d(1+O_d(\epsilon^2))$
uniformly in $P$. Fix $n,d$ and let trace-one precisions approach
$e_1e_1^\top$. With $S=GG^\top$, orthogonal invariance gives
$W^{-1}\stackrel{\rm d}{=}P^{1/2}S^{-1}P^{1/2}$.
Its largest eigenvalue converges in law to $(S^{-1})_{11}$.
Projection of the first row of $G$ off the remaining rows gives
$1/(S^{-1})_{11}\sim\chi^2_d$. Hence $X$ converges in law to $\chi_d$,
and $\mu_d\to m_d$ by dominated convergence. Taking the profile limit
first and then letting $\epsilon\downarrow0$ gives
\[
 \frac{c_{n,d}}d\,m_d=\frac{1}{2^{d/2}\Gamma(1+d/2)} .
\]
Using $m_j=2^{j/2}\Gamma((j+1)/2)/\sqrt\pi$ and gamma duplication
gives $c_{n,d}=1/(d-1)!$. In dimension one the same calculation
applies directly with $X\sim\chi_d$.

\begin{proof}[Proof of Theorem~\ref{thm:rect-est}]
Substitute $x=\epsilon t$ in \eqref{eq:rect-prob-integral}.
The distribution of $T$ gives \eqref{eq:rect-est}, and
\eqref{eq:rect-deficit} gives \eqref{eq:rect-prob}. For each fixed
$r\geq1$, $1-A^r\leq r(1-A)$ on $[0,1]$. It follows that
\[
 \E Z_\epsilon^r=(\epsilon^d/d!)^r\mu_{dr}
             \bigl(1+O_{d,r}(\epsilon^2)\bigr).
\]
To see that the moment ratio is uniformly bounded, let $\sigma_S$
be uniform probability on unit vectors and put
$c=\int|v_1|^d\,d\sigma_S(v)$. The identity
$\norm z_2^d=c^{-1}\int|v^\top z|^d\,d\sigma_S(v)$ and
Minkowski's integral inequality give
\[
 \frac{(\E R^{dr})^{1/r}}{\E R^d}\leq\frac{m_{dr}^{1/r}}{m_d}.
\]
Indeed, for each $v$, $v^\top z$ is a scalar Gaussian, so the ratio
of the $L^r$ and $L^1$ norms of $|v^\top z|^d$ is the constant on
the right. This also follows from the Gaussian moment comparison
in~\cite[Corollary~3]{LatalaOleszkiewicz1999}. The moment bound yields the
uniform additive remainder in \eqref{eq:rect-lrv}. The bound on the
limiting moment ratio is attained at $n=1$ and approached in every
dimension by the trace-one profiles used above. Setting $r=2$ proves \eqref{eq:rect-c}.
\end{proof}

\subsection{The coefficient at small thresholds}

The coefficient $\mu_d/d!$ in \eqref{eq:rect-prob} has a useful
interpretation in terms of earlier hard-edge estimates.

A related spherical coefficient was proposed in~\cite[Sec.~10.1, Eq.~(10.2)]{Haggblom2026}. For $U$ uniform on the sphere, put $\Psi_{n,d}=\E(nU^\top P U/Q)^{d/2}$. The length and direction
of a standard Gaussian vector are independent, so
\[
 \E R^d=\E\big[(\chi_n/\sqrt n)^d\big]\,\Psi_{n,d}.
\]
At fixed $d$ the radial factor tends to one as $n\to\infty$.
Equation~\eqref{eq:rect-prob} gives the finite-dimensional Gaussian
coefficient with its normalization and a uniform remainder. The exact
probability at $d=2$ is $1-e^{-\epsilon^2/2}$ at every covariance,
as follows by translating the Wishart cone when the determinant exponent
is zero. This also follows from Khatri's formula~\cite{Khatri1972}
and appears in~\cite[Proposition~10.3]{Haggblom2026}. The non-Gaussian comparison
in Conjecture~10.1 of that work is a separate question.

For odd $k=2l-1$, Khatri's finite zonal-polynomial
expansion~\cite{Khatri1972}, as stated in
\cite[Sec.~2.2, Proposition~2]{HashiguchiNiki2006}, already gives the
marginal probability. The first degree omitted from the gap sum is $l$.
Its omitted term is proportional to the one-row zonal polynomial of
$P/Q$, hence to $\E(g^\top Pg/Q)^l$. At every higher degree, positivity
on the positive cone bounds the omitted sum by the full power of the
trace. Under trace normalization this gives an absolute remainder
$O_k(\epsilon^{2l+2})$ and, since $\E R^{2l}\geq1$, a relative remainder
$O_k(\epsilon^2)$. The disintegration above treats both parities and
also identifies the moments of the sampling weights.

\subsection{A depth distribution for all thresholds}

For a small cutoff, sampling $x=\epsilon T$ matches the density of
the minimum near zero. When $\epsilon\geq1$, the proposal assigns only
$\epsilon^{-d}$ of its mass to $[0,1]$, although that interval still
contributes $p_k(1)$ to the desired probability. We change the distribution
of the proposed minimum, or depth, so that this mass stays bounded away
from zero as the threshold grows.

Put $b(x)=x/\sqrt{1+x^2}$
for $x\geq0$. With the same $(g,H,T)$, set
$x=b^{-1}(b(\epsilon)T)$ and define
\begin{equation}\label{eq:rect-all-weight}
 Z_\epsilon^*=\frac{b(\epsilon)^d}{d!}\,R^d
                       (1+x^2)^{1+d/2} A_x .
\end{equation}

\begin{corollary}[Uniform relative moments]\label{cor:rect-all}
For every $\epsilon>0$, $\E Z_\epsilon^*=p_k(\epsilon)$.
For every fixed $d$ and $r\geq1$,
\[
 \sup_{n\geq1,\ P\succ0,\ \epsilon>0}
     \frac{\E (Z_\epsilon^*)^r}{p_k(\epsilon)^r}<\infty .
\]
The sharp small-threshold limit in \eqref{eq:rect-lrv} holds for
$Z_\epsilon^*$ as well.
\end{corollary}
\begin{proof}
The density of $x$ on $(0,\epsilon)$ is
$d x^{d-1}(1+x^2)^{-1-d/2}/b(\epsilon)^d$. Substitution in
\eqref{eq:rect-prob-integral} proves unbiasedness.
The inequality $1-t\leq e^{-t}$ gives $A_x\leq e^{-x^2D}$,
also when $A_x=0$. The variable $D$ is the weighted mean of $1/2$
and the diagonal ratios $(H^{-1})_{ii}/(P_u)_{ii}$, with weights
$q/Q$ and $(P_u)_{ii}/Q$. Convexity of $t\mapsto e^{-rx^2t}$ and
\eqref{eq:rect-inverse-diagonal} give, for $J\sim\chi^2_{d+2}$,
\[
 \E[A_x^r\mid g]\leq \frac qQ e^{-rx^2/2}
          +\left(1-\frac qQ\right)\E e^{-rx^2/J}.
\]
For $x\geq1$, $e^{-t}\leq (L/e)^L t^{-L}$ for every $L>0$, and
all positive moments of $J$ are finite. Choosing $L\geq r(1+d/2)$
shows that $(1+x^2)^{r(1+d/2)}\E[A_x^r\mid g]$ is bounded
uniformly in $x,g,n,P$. Monotonicity of $p_k$ and
\eqref{eq:rect-prob} applied at $\min(\epsilon,1)$ give
\[
 p_k(\epsilon)\geq
 \left(1-\frac{\max(1,d/2)}{d+2}\right)
                 \frac{\mu_d}{d!}\,b(\epsilon)^d .
\]
The moment ratio bound in Theorem~\ref{thm:rect-est} now proves the
uniform assertion. On $0<x<\epsilon\leq1$ the density ratio of this
depth law to the original law of $\epsilon T$, and the reciprocal
ratio, are both $1+O_d(\epsilon^2)$ uniformly. The two importance
weights differ at each $x$ by that reciprocal ratio. Integrating their
$r$th powers therefore gives the same expansion \eqref{eq:rect-lrv}.
\end{proof}

For a finite sample bound near zero, the simpler weight
\eqref{eq:rect-est} suffices. Put $a_d=\max(1,d/2)/(d+2)$.
For $0<\epsilon\leq1$, the bound $A_x\leq1$, \eqref{eq:rect-prob}
and the moment comparison in Theorem~\ref{thm:rect-est} give
\begin{equation}\label{eq:rect-finite}
 \frac{\E Z_\epsilon^2}{p_k(\epsilon)^2}
 \leq\frac{\mu_{2d}}{\mu_d^2(1-a_d\epsilon^2)^2}
 \leq\frac{m_{2d}}{m_d^2(1-a_d\epsilon^2)^2}.
\end{equation}
The last bound tends to the sharp worst-profile relative second moment.
For $d\geq2$, we may use the ordinary matrix event indicator at
$\epsilon>1$. Since $\mu_d\geq1$ and $p_k(\epsilon)\geq p_k(1)$,
this gives a hybrid estimator with relative second moment at most
\[
 K_d=\max\!\left\{\frac{m_{2d}}{m_d^2(1-a_d)^2},
                      \frac{d!}{1-a_d}\right\}.
\]
Thus $\lceil(K_d-1)/\delta^2\rceil$ independent draws suffice for
relative root mean square error $\delta$. The same split bounds every
fixed normalized moment, using $A_x\leq1$ below the cutoff and
$p_k(1)^{1-r}$ above it. The weight~\eqref{eq:rect-all-weight} uses a
single complementary construction across the entire range.

For dense $P$ we may factor the precision once in $O(n^3)$ work.
Both complementary samplers use $O_k(n^3)$ work and
$O(n^2)$ storage per draw at fixed $k$. Form $P_u=C^\top C$
by Cholesky factorization. Solve $CZ=G_0$ for a standard Gaussian
matrix $G_0$ with $m+1$ columns and put $H=ZZ^\top$. At $t=x^2/Q$,
return zero unless $H-tI\succ0$. On this support Cholesky factors give
$\log A_x=-tq/2+\log\det(H-tI)-\log\det H$.
The support test near singularity depends on numerical precision.

The constants in the rectangular bounds may depend on the excess
number of columns. Already $m_{2d}/m_d^2$ grows with $d$.
At $k=0$ the square estimator of Section~\ref{sec:variance} has
the same sharp limiting relative variance and requires only the
normalized Gaussian radius.

\subsection{The choice of complementary matrix law}
\label{sec:proposal-comparison}

The factor $\epsilon^d$ in \eqref{eq:rect-est} accounts for the rarity
of the event. A separate choice controls the dependence on dimension. One can retain
$\det L$ from the gap product in the weight or absorb it into the
Wishart density, as in \eqref{eq:rect-H}. We first compare the two laws
at arbitrary covariance and then give a lower bound for a class of
white Wishart importance samplers. Throughout this subsection $n\geq2$.

\begin{lemma}[Determinant change of measure]\label{lem:det-tilt}
Let $\Lambda$ be positive definite of size $n-1$, and let
\[
 C\sim\mathcal W_{n-1}(m-1,\Lambda),\qquad
 H\sim\mathcal W_{n-1}(m+1,\Lambda).
\]
Set
\[
 D(C)=\frac{\det C}{\E\det C},\qquad
 \kappa_{m,d}=\frac{m(m+1)}{d(d+1)}.
\]
If $f$ is a bounded nonnegative measurable function on positive definite
matrices, nondecreasing in the positive semidefinite order, then
\begin{equation}\label{eq:det-tilt}
 \E[D(C)f(C)]=\E f(H),\qquad
 \E[D(C)^2 f(C)^2]\geq\kappa_{m,d}\,\E[f(H)^2].
\end{equation}
\end{lemma}
\begin{proof}
Multiplication by $\det C$ raises the degrees of freedom in the Wishart
density by two. Thus weighting the law of $C$ by $D(C)$ gives the law of
$H$, and weighting by $D(C)^2/\E[D(C)^2]$ gives the law of
$H_+\sim\mathcal W_{n-1}(m+3,\Lambda)$.

Whitening cancels the scale factor $\det\Lambda$ in $D(C)$.
Orthogonalizing the $n-1$ independent rows of the whitened Gaussian data
matrix expresses its Gram determinant as the product of independent
$\chi_j^2$ variables, $d\leq j\leq m-1$. Indeed, given the preceding
rows, each squared residual length has the chi-square law with the
remaining dimension, independently of those rows. Consequently
\[
 \E[D(C)^2]=\prod_{j=d}^{m-1}\frac{j+2}{j}=\kappa_{m,d}.
\]
Couple $H_+$ to $H$ by adding two independent $N(0,\Lambda)$ columns
to the data matrix for $H$. Then $H_+\succeq H$, so
$\E[f(H_+)^2]\geq\E[f(H)^2]$. The two changes of measure give
\eqref{eq:det-tilt}.
\end{proof}

For $s\geq0$ and positive definite $L$, write
\[
 G_s(L)=\prod_{j=1}^{n-1}\left(1-\frac{s}{\lambda_j(L)}\right)_+,
 \qquad y_+=\max\{y,0\}.
\]
The product agrees with $\det(I-sL^{-1})$ when $L\succ sI$ and vanishes
otherwise. Each ordered eigenvalue is nondecreasing in the positive
semidefinite order, so $G_s$ satisfies the lemma.

\begin{corollary}[Comparison at fixed direction and depth]
\label{cor:matched-proposals}
Let $Z$ be either \eqref{eq:rect-est} or \eqref{eq:rect-all-weight}.
Conditionally on $(g,T)$, write $Z=c\,G_{x^2/Q}(H)$, where $c$ includes
all scalar factors. Keep $(g,T)$ unchanged, draw
$C\sim\mathcal W_{n-1}(m-1,P_u^{-1})$ conditionally on $(g,T)$, and put
\[
 \widetilde Z=c\,\frac{\det C}{\E[\det C\mid g,T]}\,G_{x^2/Q}(C).
\]
Then $\E\widetilde Z=\E Z=p_k(\epsilon)$ and
\begin{equation}\label{eq:matched-proposals}
 1+\RV(\widetilde Z)\geq\kappa_{m,d}\bigl(1+\RV(Z)\bigr).
\end{equation}
\end{corollary}
\begin{proof}
Apply Lemma~\ref{lem:det-tilt} with $\Lambda=P_u^{-1}$ conditionally
on $(g,T)$. Integrate the two relations over $(g,T)$ and divide the
second by the square of the common mean.
\end{proof}

We next allow the last sampling step to vary. In the white real model,
the first step of Jiang, Leder and Xu~\cite[Sec.~2.4, p.~1620]{JiangLederXu2017}
samples the spectrum of $C\sim\mathcal W_{n-1}(m-1,I)$.
We ask how much variance remains if the least eigenvalue is integrated
exactly after this step.

Let $P=I$ and let $t>0$ denote a cutoff for the eigenvalue itself.
Then $F(t)=\P\{\lambda_{\min}(GG^\top)\leq t\}=p_k(\sqrt{nt})$.
Define
\[
 h_t(L)=\int_0^t \ell^{d/2-1}e^{-\ell/2}G_\ell(L)\,d\ell,\qquad
 a_{n,m}=\frac{n^{d/2}\mu_d}{2(d-1)!}.
\]
In this model $q=1$, $Q=n$, and the conditional law of $H$ is
$\mathcal W_{n-1}(m+1,I)$ independently of $g$. Substituting
$x=\sqrt{n\ell}$ in \eqref{eq:rect-prob-integral} therefore gives
\[
 F(t)=a_{n,m}\E h_t(H)=a_{n,m}\E[D(C)h_t(C)] .
\]
In the joint eigenvalue density, the gap product for a smallest root
$\ell$ is $\det(C-\ell I)$ on $C\succ\ell I$. Thus $a_{n,m}D(C)h_t(C)$
is the contribution obtained by integrating out that root against the
target density relative to the first-stage proposal.

\begin{proposition}[A lower bound for a fixed first-stage law]
\label{prop:proposal-lower}
Let $C\sim\mathcal W_{n-1}(m-1,I)$. Suppose an integrable weight $L_t$
satisfies
\begin{equation}\label{eq:likelihood-condition}
 \E[L_t\mid\operatorname{spec} C]=a_{n,m}D(C)h_t(C).
\end{equation}
Then $\E L_t=F(t)$ and, for every $t>0$,
\begin{equation}\label{eq:proposal-lower}
 \frac{\E L_t^2}{F(t)^2}\geq \frac{m(m+1)}{d(d+1)} .
\end{equation}
For $L_t=a_{n,m}D(C)h_t(C)$ the ratio tends to this lower bound as
$t\downarrow0$ at fixed $n,m$.
\end{proposition}
\begin{proof}
The conditional mean gives unbiasedness. The function $h_t$ is bounded,
nonnegative and nondecreasing in the positive semidefinite order.
By conditional Jensen, Lemma~\ref{lem:det-tilt} and Jensen once more,
\[
 \E L_t^2
 \geq a_{n,m}^2\E[D(C)^2h_t(C)^2]
 \geq a_{n,m}^2\kappa_{m,d}\E[h_t(H)^2]
 \geq\kappa_{m,d}F(t)^2 .
\]
For each positive definite $L$, the ratio $h_t(L)/(2t^{d/2}/d)$
lies in $[0,1]$ and tends to one as $t\downarrow0$. Apply dominated
convergence to $H$ and to the matrix $H_+$ in the second change of
measure in Lemma~\ref{lem:det-tilt}. For the exactly integrated weight
the ratio in \eqref{eq:proposal-lower} is
$\kappa_{m,d}\E[h_t(H_+)^2]/(\E h_t(H))^2$, which proves the limit.
\end{proof}

At fixed $k$ the bound in \eqref{eq:proposal-lower} grows quadratically
in $n$, even with exact integration of the final root. For the proposed depth distribution,
Corollary~\ref{cor:rect-all} bounds the relative second moment of
$Z_\epsilon^*$ uniformly in $n$. Condition~\eqref{eq:likelihood-condition}
is essential to this comparison. It covers likelihood estimators with
the specified conditional target, including any valid proposal for
the last root with the usual likelihood correction. In the regime
$m/n\to\infty$ of Jiang, Leder and Xu~\cite[Theorem~5]{JiangLederXu2017},
$\kappa_{m,d}\to1$, consistently with their efficiency results.

\subsection{Effect of shifting the complementary eigenvalues}

Even with $m+1$ columns, the choice of coordinates affects moment
existence. Recall that $a=(k-1)/2$. For fixed $u,x$, translate the matrix
in the integral
for $\E[A_x\mid u]$ by writing $H=K+(x^2/Q)I$. Since
$q+\tr P_u=Q$, the transformed density gives
\[
 \E[A_x\mid u]=
 \E\!\left[e^{-x^2/2}\det(I+x^2K^{-1}/Q)^a\mid u\right],
 \qquad K\mid u\sim\mathcal W_{n-1}(m+1,P_u^{-1}).
\]
Thus replacing $A_{\epsilon T}$ in \eqref{eq:rect-est} by the sampled
expression on the right, with $K$ conditionally independent of $(R,T)$
given $u$, also gives an unbiased estimator. Denote it by $Z_\epsilon^{\rm sh}$.
When $k\geq2$, $n\geq2$, $r>0$ and $\epsilon>0$ its exact moment criterion is
\begin{equation}\label{eq:rect-raw-moment}
 \E[(Z_\epsilon^{\rm sh})^r]<\infty\quad\Longleftrightarrow\quad r(k-1)<k+3 .
\end{equation}
Indeed, fix $x>0$. The determinant factors in the moment integral are
\[
 (\det K)^{d/2-ar}\,\det(K+(x^2/Q)I)^{ar}.
\]
The second factor is bounded above and below by positive constants
on bounded sets at this depth. Its growth at infinity is at most
polynomial, uniformly for $0<x\leq\epsilon$ at a fixed profile. The matrix gamma integral is finite at the boundary
exactly when $d/2-ar>-1$ by~\cite[Sec.~35.3]{DLMF}. The eigenvalues
of $P_u$ stay between the extreme eigenvalues of $P$, so the finite
conditional bounds are uniform over $u$ at each fixed $P$. For
$k\leq1$ the shifted correction is bounded by one. In dimension one
its determinant equals one. Hence infinite variance begins at $k=5$
in dimension at least two for the shifted weight. The unshifted
estimator \eqref{eq:rect-est} has finite moments at every positive
threshold for all $k$.

\section{Concluding remarks}

The square and rectangular estimators separate the scale of a small
probability from the randomness left to simulate. In the square case
the mean Gaussian radius determines the worst relative variance.
A single set of radii estimates the entire probability curve. This is
particularly useful when inverse actions are available but the spectrum
would have to be recomputed for each new factor.

With $k$ extra columns, the leading power of the threshold is
$k+1$. Factoring out this power accounts for rarity. Absorbing the
determinant into the complementary Wishart law controls the dependence
on dimension, and leaving the complementary eigenvalues unshifted keeps
the correction bounded. With the depth distribution of
Corollary~\ref{cor:rect-all}, the relative moments of each fixed order
are bounded uniformly in dimension, covariance and threshold for fixed $k$.

\appendix
\section{Estimation from inverse actions alone}\label{sec:actions}

Suppose $\tau>0$ is prescribed and we can apply $B$ but do not know
$Q$. We give two ways to estimate $p$ in Theorem~\ref{thm:square}.
Neither requires the normalized threshold as input. Recall that
$s_2=\sum_iw_i^2$ and $w_*=\max_i w_i$. For the analysis put
$b=\tau^2Q/2=\epsilon^2/2$, $v=\pi/2-1$ and $H(t)=1-e^{-t}$. We use
\begin{equation}\label{eq:concave-error}
 |H(tx)-H(t)|\leq H(t)|x-1|\qquad(t,x\geq0),
\end{equation}
which follows from monotonicity, concavity and $H(0)=0$.
Also $H(b)\leq p$, and for $0<\epsilon\leq1$,
\eqref{eq:profile-free-moments} gives $p\geq\epsilon/4$.

\begin{proposition}[Reusing the probes]\label{prop:plugin}
For independent Gaussian probes as in~\eqref{eq:factor-weight}, set
$r_i=\|Bg_i\|_2$, $\widehat Q=N^{-1}\sum_i r_i^2$ and
$U=N^{-1}\sum_i e^{-\tau r_i}$. Then
$\widetilde p_N=1-e^{-\tau^2\widehat Q/2}U$ satisfies
\[
 0\leq\frac{p-\E\widetilde p_N}{p}\leq\frac2N,\qquad
 \frac{\|\widetilde p_N-p\|_{L^2}}p
 \leq\frac{\sqrt v+\sqrt{2s_2}\,H(b)/p}{\sqrt N}
 \leq\frac{\sqrt v+\sqrt2}{\sqrt N}.
\]
\end{proposition}
\begin{proof}
Write $S=\widehat Q/Q$. Then $\E S=1$ and $\Var S=2s_2/N$ since
$r_i^2/Q$ has the law of $R_w^2$.
By~\eqref{eq:concave-error},
$|\widetilde p_N-\widehat p_N|\leq H(b)|S-1|$.
The triangle inequality and Theorem~\ref{thm:square} give the error bound.

For the bias, independence across probes gives
$N\E[U(S-1)]=\E[e^{-\tau r_1}(r_1^2/Q-1)]\in[-1,0]$.
The lower bound uses $0\leq e^{-\tau r_1}\leq1$. For the upper bound
subtract $e^{-\epsilon}$ from the exponential inside the expectation.
Taylor's formula gives, for $x\geq0$,
\[
 0\leq e^{-bx}-e^{-b}+be^{-b}(x-1)
 \leq[1-(1+b)e^{-b}](x-1)^2 ,
\]
since the integral remainder coefficient
$b^2\int_0^1(1-t)e^{-b(1+t(x-1))}\,dt$ is largest at $x=0$.
Taking $x=S$, multiplying by $U$ and averaging yields
\[
 0\leq N(p-\E\widetilde p_N)\leq be^{-b}+2s_2[1-(1+b)e^{-b}]
 \leq2H(b).
\]
\end{proof}

The same probes also control the whole curve when $Q$ is unknown.
Write $p(\tau)=p_w(\tau\sqrt Q)$ and use $S=\widehat Q/Q$ at every
physical threshold. Then
\begin{equation}\label{eq:plugin-curve}
 \left\|\sup_{\tau>0}\left|\frac{\widetilde p_N(\tau)}{p(\tau)}-1\right|\right\|_{L^2}
 \leq\frac{\pi\sqrt{2w_*}+\sqrt{2s_2}}{\sqrt N}
 \leq(\pi+1)\sqrt{\frac{2w_*}{N}} .
\end{equation}
Indeed, $H(b)\leq p(\tau)$, so the supremum is bounded by
$Z_N+|S-1|$. Apply Proposition~\ref{prop:simultaneous} and the triangle
inequality, then use $s_2\leq w_*\sum_iw_i=w_*$.

At a fixed threshold the additional term in Proposition~\ref{prop:plugin}
is small in the rare-event regime, since
$H(b)/p\leq2\epsilon$ for $\epsilon\leq1$. To avoid subtraction near
one, evaluate $H(t)$ as \texttt{-expm1(-t)} and use
$\widetilde p_N=H(bS)+e^{-bS}N^{-1}\sum_i H(\tau r_i)$.
For the original mean, relative errors at most $\eta<1$ in the
nonnegative exponents change the mean by at most $\eta\widehat p_N$
by~\eqref{eq:concave-error}. Thus a relative root mean square bound
$\delta$ becomes $\delta+\eta\sqrt{1+\delta^2}$, by unbiasedness
and the triangle inequality. This estimate assumes the stated
accuracy of the exponents, including the inverse actions.

To retain unbiasedness we need to estimate a nonlinear function of
an expectation. Jacob and Thiery~\cite{JacobThiery2015} show that
there is no universal nonnegative unbiased construction for a
nonconstant function of the mean of arbitrary real-valued inputs.
Here the inner observations are nonnegative and the function is
increasing and concave. For a general approach based on randomized
Taylor expansions see Chopin et al.~\cite{ChopinEtAl2025}.
We apply the antithetic randomization of
Blanchet and Glynn~\cite[Sec.~2]{BlanchetGlynn2015} conditionally on
a standard Gaussian probe $g$. Set $a=\tau\|Bg\|_2$,
$F_g(x)=1-e^{-a-\tau^2x/2}$ and $Y=F_g(Q)$. Independently draw
$L$ with $\pi_\ell=\P\{L=\ell\}=(2/3)3^{-\ell}$ for $\ell\geq0$.
Given $L=\ell$, put $m=2^\ell$ and take $2m$ fresh independent
standard Gaussian probes $h_i$. Let $A,D$ be the means of
$X_i=\|Bh_i\|_2^2$ over the first and second halves. Return
\begin{equation}\label{eq:randomized}
 W=F_g(X_1)+\Delta_L/\pi_L,\qquad
 \Delta_\ell=\tfrac12 e^{-a}
          \bigl(e^{-\tau^2 A/4}-e^{-\tau^2 D/4}\bigr)^2 .
\end{equation}

\begin{proposition}[Randomizing the number of probes]\label{prop:randomized}
The weight $W$ is nonnegative, $\E[W\mid g]=Y$ and $\E W=p$. Moreover,
\[
 0\leq\RV(W)-\RV(Y)
 \leq\left(\frac{\sqrt{2s_2}\,H(b)+\sqrt{1440}\,s_2 H(b/2)^2}{p}\right)^2
 \leq(\sqrt2+\sqrt{1440})^2 .
\]
For $\epsilon\leq1$ the excess is at most $196s_2\epsilon^2$.
Thus $W$ has the same limiting relative variance as $Y$ at zero.
One replicate uses five inverse actions in expectation. For the stated
level law the call count has infinite second moment and $\E W^3=\infty$.
\end{proposition}
\begin{proof}
The correction is $F_g((A+D)/2)-(F_g(A)+F_g(D))/2$.
At fixed $g$ and level $\ell$ its expectation is the difference
of the expectations of $F_g$ at sample means of sizes $2m$ and $m$.
Averaging $\Delta_L/\pi_L$ over $L$ sums these nonnegative differences.
The series telescopes to $F_g(Q)-\E[F_g(X_1)\mid g]$ by the law
of large numbers and bounded convergence.
Reusing $X_1$ in the base term leaves this identity unchanged.

At level $\ell$, each centered standard Gaussian square has second
and fourth moments $2$ and $60$. Independence gives
\[
 \E(A/Q-1)^4=12s_2^2/m^2+48\sum_i w_i^4/m^3\leq60s_2^2/m^2 .
\]
Apply~\eqref{eq:concave-error} at $t=b/2$ to $A/Q,D/Q$ and use
$(u+v)^4\leq8(u^4+v^4)$ to obtain
$\E\Delta_\ell^2\leq240s_2^2 H(b/2)^4\,4^{-\ell}$.
Since $\sum_\ell4^{-\ell}/\pi_\ell=6$ and
$\|F_g(X_1)-Y\|_{L^2}\leq\sqrt{2s_2}H(b)$, the triangle inequality
bounds $\|W-Y\|_{L^2}$. Its square divided by $p^2$ is the excess
relative variance by conditioning. Use $H(b/2)^2\leq H(b)\leq p$.
For $\epsilon\leq1$, $H(b/2)^2/p\leq\epsilon^3/4$, giving the bound
$16s_2\epsilon^2+180s_2^2\epsilon^6\leq196s_2\epsilon^2$.

The call count $1+2\cdot2^L$ has the stated moments by geometric
summation. For fixed parameters and $m=2^\ell$ at level $\ell$,
\[
 L_m=\E e^{-bA/Q}=\prod_i(1+2bw_i/m)^{-m/2}
 =e^{-b}\bigl(1+b^2s_2/m+O(m^{-2})\bigr).
\]
Hence $\E\Delta_\ell=\E[e^{-a}](L_m-L_{2m})$ is asymptotic to a
positive multiple of $2^{-\ell}$. Jensen's inequality gives
$\E W^3\geq\sum_\ell(\E\Delta_\ell)^3/\pi_\ell^2=\infty$.
\end{proof}

\begin{samepage}
For relative root mean square error at most $\delta>0$, a sufficient
number of independent replicates is
\[
 N=\left\lceil\frac{v+(\sqrt2+\sqrt{1440})^2}{\delta^2}\right\rceil .
\]
The expected number of inverse actions is $5N$, with no deterministic
upper bound. This uniform prescription is conservative. If
an upper bound $\epsilon_0\leq1$ on $\tau\sqrt Q$ is available, the term
$(\sqrt2+\sqrt{1440})^2$ may be replaced by $196\epsilon_0^2$ since
$s_2\leq1$. A replicate can exceed one. Clipping it at one would
introduce downward bias.
\par\end{samepage}

\section*{Declarations}

The author used OpenAI's ChatGPT to assist with literature searches and spell checking of the manuscript, and OpenAI's Codex and Wolfram Alpha for derivations of code for numerical experiments and calculations. The author takes responsibility for the contents of the paper.

\end{document}